\documentclass[11pt,a4paper]{article}
\usepackage[T1]{fontenc}
\usepackage{lmodern,amsmath,amssymb,amsthm,booktabs,array,microtype}
\DisableLigatures{encoding=T1,family=lmtt}
\usepackage[a4paper,margin=27mm]{geometry}
\usepackage[colorlinks=true,linkcolor=blue,citecolor=blue,urlcolor=blue]{hyperref}
\newtheorem{theorem}{Theorem}
\newtheorem{lemma}[theorem]{Lemma}
\newtheorem{proposition}[theorem]{Proposition}
\newtheorem{corollary}[theorem]{Corollary}
\newtheorem{conjecture}{Conjecture}
\theoremstyle{remark}
\newtheorem{remark}[theorem]{Remark}

\newcommand{\supp}{\operatorname{supp}}
\newcommand{\Newt}{\operatorname{Newt}}
\newcommand{\Z}{\mathbb Z}
\newcommand{\Q}{\mathbb Q}
\newcommand{\R}{\mathbb R}
\newcommand{\C}{\mathbb C}
\newcommand{\F}{\mathbb F}
\newcommand{\E}{\mathcal E}
\newcommand{\RR}{\mathcal R}
\newcommand{\cO}{\mathcal O}
\newcommand{\cC}{\mathcal C}
\newcommand{\cL}{\mathcal L}
\newcommand{\TCP}{\mathit{TCP}}

\hypersetup{pdftitle={Primitive ternary complementary pairs: structure and classification},pdfauthor={Stelios Georgiou and Stella Stylianou}}

\title{Primitive ternary complementary pairs:\\structure and classification}
\author{Stelios Georgiou$^{a,*}$\qquad Stella Stylianou$^{a}$\\[3pt]
\small $^{a}$School of Science, RMIT University, 124 La Trobe Street, Melbourne VIC 3000, Australia\\
\small $^{*}$Corresponding author.\quad \texttt{stelios.georgiou@rmit.edu.au}}
\newcommand*{\ZenodoDOI}{10.5281/zenodo.25672046}
\newcommand{\ZenodoYear}{2026}
\newcommand{\ZenodoLink}{\href{https://doi.org/\ZenodoDOI}{\texttt{https://doi.org/\ZenodoDOI}}}
\date{}

\begin{document}
\maketitle

\begin{abstract}
A pair of ternary sequences is complementary if the sum of their non-periodic autocorrelations vanishes at every positive shift. Craigen and Koukouvinos conjectured that each weight admits only finitely many inequivalent primitive ternary complementary pairs. We give a finite procedure for deciding this question at any prescribed weight. For fixed signs of the nonzero entries, cancellation of the autocorrelation coefficients gives a finite family of rational polyhedral cones in the positions of these entries. We show how to determine which cones consist entirely of products. We also prove that if one array of a ternary complementary array pair has $r\ge3$ nonzero entries, then the rank of the pair is at most $r-2$. A computer enumeration of these cones gives exactly $8$, $7$, $15$, $12$ and $81$ inequivalent primitive pairs of weights $10$, $13$, $16$, $17$ and $20$, respectively. This proves the conjecture for every admissible weight up to $20$. Of the $123$ classes, $21$ are absent from the tables published in 2006 and 2007, including seven of weight $20$ and length $20$.
\end{abstract}


\section{Introduction}

How far must one search by length to find all primitive ternary complementary pairs of a given weight? At weight $17$ the longest pair in the earlier tables~\cite{CGGK2006,CGK2007} has length $22$. There are no primitive pairs at any of the next eight lengths, yet there is a primitive pair of length $31$ and another of length $33$. A search by length alone cannot establish completeness without a proved stopping criterion. We obtain such a criterion by studying the differences between the positions of the nonzero entries.

For a sequence $A=(a_0,a_1,\ldots,a_{n-1})$, the \emph{non-periodic autocorrelation} at shift $s$ is~\cite{GK2001,GKMS2001}
\begin{equation}\label{eq:npaf}
 N_A(s)=\sum_{i=0}^{n-s-1}a_ia_{i+s},\qquad s=0,1,\ldots,n-1.
\end{equation}
Two sequences $A$ and $B$ of length $n$ form a \emph{complementary pair} if $N_A(s)+N_B(s)=0$ for $1\le s<n$. A binary complementary pair, with entries in $\{1,-1\}$, is a \emph{Golay pair}. Allowing zero entries gives the \emph{ternary complementary pairs} (TCPs) introduced by Gavish and Lempel~\cite{GL1994}. We write $\TCP(n,w)$ for a pair $A;B$ of length $n$ and \emph{weight} $w$, where $w$ counts the nonzero entries in both sequences together.

Complementary pairs have applications in signal processing, range finding and spectroscopy~\cite{CK2001}. They also give a construction of weighing matrices. A \emph{weighing matrix} $W(n,k)$ is an $n\times n$ matrix $W$ with entries in $\{0,1,-1\}$ satisfying $WW^T=kI_n$~\cite{GK2001}. Let $C$ and $D$ be the circulant matrices with first rows $A$ and $B$, respectively. The periodic autocorrelation of $A$ at shift $s$ is $N_A(s)+N_A(n-s)$ for $1\le s<n$. Thus for a $\TCP(n,w)$ the periodic autocorrelations of $A$ and $B$ also add to zero at every such shift. Hence $CC^T+DD^T=wI_n$ and, since circulant matrices commute,
\[
 W=\begin{pmatrix}C&D\\-D^T&C^T\end{pmatrix}
\]
is a weighing matrix $W(2n,w)$~\cite{AKKS2010,CK2001,KKSS2010,KS2011}. The periodic condition used in such constructions~\cite{Egan2020,GDK2012} allows cancellation between shifts $s$ and $n-s$. For a TCP we require cancellation at each positive shift separately.

For fixed $n$, specifying the number of zeros in the pair, its \emph{deficiency}, is equivalent to specifying $w$, since the deficiency is $2n-w$. This gives a convenient way to organise a search at each length~\cite{GS2001}. Craigen and Koukouvinos~\cite{CK2001} proposed fixing the weight and allowing the length to vary. They described how to construct the pairs then known from a small collection of \emph{primitive} pairs. Subsequent work developed the theory of the supports, the product construction and the classification of primitive pairs~\cite{Craigen2003,Craigen2006,CGGK2006,CGK2007}.

There are restrictions on the weight. If $p$ and $q$ are the sums of the entries of $A$ and $B$, respectively, then $p^2+q^2=w$~\cite[Lemma~5]{CK2001}. Moreover, by a result of Eliahou, Kervaire and Saffari~\cite{EKS1990,EKS1991}, no positive weight can have a divisor congruent to $3$ modulo $4$~\cite[Corollary~4]{CK2001}. The admissible positive weights up to $20$ are therefore
\[
  1,\ 2,\ 4,\ 5,\ 8,\ 10,\ 13,\ 16,\ 17,\ 20.
\]

Inserting the same number of zeros between successive entries in both sequences preserves the weight and complementarity. The resulting pairs are equivalent under expansion. Once we identify equivalent pairs and exclude products and proper expansions, the question becomes the following.

\begin{conjecture}[{\cite[Conjecture~3]{CK2001}}]\label{conj:finite}
For any $w$, there are only finitely many primitive ternary complementary pairs of weight~$w$.
\end{conjecture}

Equivalently, for each weight there are only finitely many lengths at which a primitive pair occurs. We use the product introduced by Craigen~\cite{Craigen2006} and the corresponding definition of primitivity adopted in~\cite{CGK2007}. Section~\ref{sec:prelim} recalls both definitions. The first weight at which this product changes the list of primitive pairs is $25$~\cite[p.~959]{CGK2007}.

For each of the weights $1,2,4$ and $5$ there is a single equivalence class, and the pair of weight $4$ is a product~\cite{CK2001}. At weight $8$ there are infinitely many classes of products, but only one primitive class~\cite[Theorem~1]{CGGK2006}. For larger weights much of the earlier evidence came from searches at fixed lengths. Table~I of~\cite{CK2001} covers lengths up to $14$. The method of affixes in~\cite{CGGK2006} extended the search to length $21$, with partial results up to length $28$. The revised table in~\cite{CGK2007} incorporated the results of searches through length $23$ and used the more general product. The greatest lengths recorded for weights $10$ and $13$ were $14$ and $19$, respectively. We prove that these are the exact maxima.

The example at weight $17$ shows why a gap in the list of lengths gives little guidance on when to stop. For a fixed weight, however, the number of differences within the two supports depends only on the distribution of the weight between the sequences. Their values may vary with the length, but there are only finitely many ways of matching them.

Craigen, Georgiou, Gibson and Koukouvinos~\cite[Section~4.3]{CGGK2006} suggested that the repeated distances required for cancellation in a sparse pair might force the nonzero entries into patterns arising from products or expansions. We make this idea precise by treating the positions as unknowns, as in the proof of the weight-$8$ classification in~\cite[Theorem~1]{CGGK2006}.

Write $A$ and $B$ also for the Hall polynomials $A(x)=\sum_{i=0}^{n-1}a_ix^i$ and $B(x)=\sum_{i=0}^{n-1}b_ix^i$ of the two sequences, and put $A^*(x)=A(x^{-1})$. Before like terms are collected in $AA^*+BB^*$, each term of positive degree comes from two nonzero entries of one sequence. Its exponent is the difference of their positions and its sign is the product of their signs. Signed differences have been used to test given sequences for compatibility~\cite{Georgiou2010,KPSZ2011}. Here we fix the signs and match each positive contribution with a negative contribution of the same degree. Each matching $\pi$ imposes homogeneous linear equations on the positions. If the equations admit a solution with the positions in each sequence strictly increasing, these solutions form a relatively open rational polyhedral cone $\cC_\pi$ (Section~\ref{sec:cones}). Up to expansion, a ray gives just one pair, whereas a cone of higher dimension gives infinitely many. For example, the pairs
\[
 1+x^a+x^b-x^{a+b}\,;\quad 1+x^a-x^b+x^{a+b}\qquad(0<a<b)
\]
of weight $8$ form a cone of dimension two. Taking $a=1$ gives all lengths greater than three, but all these pairs are products.

For fixed signs we show that the pairs which are products are exactly those whose positions satisfy one of finitely many systems of homogeneous linear equations, and that the exponents in both factors are then recovered from the positions by integral linear forms (Theorem~\ref{thm:products}). We denote the solution spaces of these systems by $\cL_\tau$.

\begin{theorem}\label{thm:criterion}
Let $w>2$. There are only finitely many inequivalent primitive TCPs of weight $w$ if and only if every nonempty cone $\cC_\pi$ of dimension at least two is contained in one of the subspaces $\cL_\tau$. For a given weight this condition can be decided by a finite computation with rational matrices.
\end{theorem}

If the condition fails at some weight, then the number of inequivalent primitive pairs of length at most $n$ has order $n^D$, where $D\ge2$ is the largest dimension of a cone $\cC_\pi$ contained in no $\cL_\tau$ (Theorem~\ref{thm:growth}). An equivalent formulation of the conjecture in terms of complementary arrays is given in Corollary~\ref{cor:arrays}. Applying the criterion we obtain complete results for the next five weights.

\begin{theorem}\label{thm:main}
The numbers of inequivalent primitive TCPs of weights $10$, $13$, $16$, $17$ and $20$, and the maximum length in each case, are given in Table~\ref{tab:scope}. Thus Conjecture~\ref{conj:finite} holds for all weights $w\le20$.
\end{theorem}

\begin{table}[htbp]
\centering
\begin{tabular}{@{}rrrl@{}}\toprule
Weight & Primitive pairs & Maximum length & Result\\\midrule
10 & 8 & 14 & Theorem~\ref{thm:ten}\\
13 & 7 & 19 & Theorem~\ref{thm:13}\\
16 & 15 & 29 & Theorem~\ref{thm:complete16}\\
17 & 12 & 33 & Theorem~\ref{thm:complete17}\\
20 & 81 & 33 & Theorem~\ref{thm:complete20}\\\bottomrule
\end{tabular}
\caption{Inequivalent primitive TCPs of weights $10$ to $20$.}\label{tab:scope}
\end{table}

Tables~\ref{tab:ten}, \ref{tab:13}, \ref{tab:complete16}, \ref{tab:complete17}, \ref{tab:classes20} and~\ref{tab:balanced20} list all these primitive pairs, organised by weight. The pairs of weights $10$ and $13$ are those of~\cite{CGGK2006,CK2001}, and we prove that these two lists are complete. At weight $16$ the pair of length $29$, and at weight $17$ the pairs of lengths $31$ and $33$, do not appear in the tables of~\cite{CGGK2006,CGK2007}. At weight $20$ we obtain $81$ pairs, of which $63$ are represented in~\cite{CGGK2006,CGK2007}. Of the remaining eighteen pairs, eleven have lengths greater than $23$, which is beyond the range of the exhaustive searches, and seven have length $20$. The comparison is given in Section~\ref{sec:compare20}.

It is convenient to consider complementary arrays as well as sequences~\cite{FJP2008,JP2007}. Let $A$, $B$ be Laurent polynomials in several variables with coefficients $0,\pm1$, and let $A^*$ be obtained from $A$ by inverting the variables. We say that $A$, $B$ form a \emph{ternary complementary array pair} of weight $w$ if $AA^*+BB^*=w$. The \emph{rank} of the pair is the dimension of the real vector space spanned by the exponents of $A$ and of $B$, after each polynomial has been multiplied by a monomial so that its constant term is nonzero. In one variable we have a TCP. A cone $\cC_\pi$ of dimension $d$ gives an array pair of rank $d$, and the following two results, which do not depend on any computation, restrict the dimensions which can occur.

\begin{theorem}\label{thm:threeterm}
If one array of a ternary complementary array pair has $r\ge3$ nonzero entries, then the rank of the pair is at most $r-2$.
\end{theorem}

\begin{theorem}\label{thm:constsign}
Let $A$, $B$ be Laurent polynomials in several variables with real coefficients such that $AA^*+BB^*$ is constant. If $A$ has at least two terms and all its coefficients have the same sign, then the pair $A$, $B$ has rank one.
\end{theorem}

By Theorem~\ref{thm:threeterm} an array with three nonzero entries forces rank one. For four nonzero entries the bound is two, and it is attained by the Golay array pair of Remark~\ref{rem:sharp}. The proof of Theorem~\ref{thm:threeterm} uses the irreducibility of a Laurent polynomial belonging to a family studied in connection with Mahler measures~\cite{BZ2016,RZ2012}, and the proof of Theorem~\ref{thm:constsign} uses convexity.

In Section~\ref{sec:prelim} we give some preliminary results. In Section~\ref{sec:threeterm} we prove Theorems~\ref{thm:threeterm} and~\ref{thm:constsign} and obtain bounds for the dimensions of the cones $\cC_\pi$ and for the lengths of the pairs. Section~\ref{sec:enum} describes the search for the cones, and in Section~\ref{sec:criterion} we treat products and prove Theorem~\ref{thm:criterion}. The complete results for weights $10$, $13$, $16$, $17$ and $20$ are given in Sections~\ref{sec:ten}--\ref{sec:twenty}. Section~\ref{sec:question} poses a question about the supports of complementary arrays. The reproducibility archive~\cite{Archive} contains the programs and computational records for all five weights. The supplementary material describes the checks on these records.

\section{Preliminary results}\label{sec:prelim}

\subsection{Pairs, equivalence and products}

\emph{Notation.} We use the following notation throughout this paper. The Hall polynomial of the sequence $A=(a_0,a_1,\ldots,a_{n-1})$ is $\sum_{i=0}^{n-1}a_ix^i$. We use the same letter $A$ for a sequence and for its Hall polynomial, and we write $A^*(x)=A(x^{-1})$. Up to a factor $x^{n-1}$, this is the Hall polynomial of the sequence obtained by reversing the entries of $A$. The coefficient of $x^s$ in $AA^*$ is $N_A(s)$ for $s\ge0$. Hence $A;B$ is a $\TCP(n,w)$ if and only if $A$ and $B$ are ternary sequences of length $n$ and
\begin{equation}\label{eq:norm}
(AA^*+BB^*)(x)=w .
\end{equation}
Putting $x=1$ gives $p^2+q^2=w$. When displaying ternary sequences, $-$ shall be short for $-1$, a convention that eliminates the need for commas. We say that the entry $a_i$ is in position $i$. Define the \emph{support} of a sequence as the set of positions in which it is nonzero; a pair of sequences is \emph{disjoint} if the two sequences have disjoint support and is \emph{conjoint} if the two sequences have the same support (which is possible only when $w$ is even)~\cite{CK2001}. Let us write $r$ and $s$ for the weights of $A$ and $B$, respectively, so that $r+s=w$. We then say that the pair has \emph{weight distribution} $(r,s)$.

The next result gives a number of transformations under which the set of ternary complementary pairs of a given weight is closed. We shall consider two pairs \emph{equivalent} if a series of these transformations converts one into the other. The first six operations we shall refer to as \emph{interchanging}, \emph{shifting}, \emph{reversing}, \emph{negating}, \emph{alternating}, and \emph{expanding} the pair, respectively; the reverse of shifting is \emph{reducing} and the reverse of expanding is \emph{contracting}.

\begin{theorem}[{\cite[Theorem~10]{CK2001}}]\label{thm:equiv}
The set of ternary complementary pairs of weight $w$ is closed under each of the following operations:
\begin{enumerate}\setlength{\itemsep}{0pt}
\item[\rm(1)] exchanging the two sequences for each other;
\item[\rm(2)] appending any number of $0$'s to either or both ends of either or both sequences;
\item[\rm(3)] reversing one or both sequences;
\item[\rm(4)] negating one or both sequences;
\item[\rm(5)] negating every second entry of both sequences;
\item[\rm(6)] inserting a fixed number of $0$'s between all pairs of consecutive entries of both sequences;
\item[\rm(7)] reversing any of the above operations, when possible.
\end{enumerate}
\end{theorem}

In terms of Hall polynomials, these operations interchange $A$ and $B$, multiply either polynomial by a power of $x$, replace either polynomial by its image under $*$ or by its negative, replace $x$ by $-x$ in both polynomials, and replace $x$ by $x^t$ in both polynomials. We allow Laurent polynomials, so that the two sequences may be shifted independently.

We say that a sequence is \emph{reduced} if its first and last entries are nonzero; a pair is reduced if it consists of two reduced sequences.

\begin{lemma}[{\cite[Lemma~1]{CK2001}}]\label{lem:span}
If one of the sequences of a reduced ternary complementary pair has length greater than $1$ then they have the same length; the first and last entries of one sequence are equal, while the other starts and ends with entries of opposite signs.
\end{lemma}

Thus, if $w>2$, both sequences of a reduced pair have at least two nonzero entries, their first nonzero entries are in position $0$, and their last nonzero entries are in the same position $N=n-1$. An obvious motivation for defining equivalence this way is economy: there is no need to record pairs equivalent to previously recorded pairs. Thus, among other considerations, we may restrict our attention to reduced ternary complementary pairs that cannot be contracted, in which the first sequence starts and ends with $1$ and the second starts with $1$ and ends with $-1$~\cite{CK2001}. A reduced pair cannot be contracted exactly when the positions of all its nonzero entries have greatest common divisor one, and we then say that the pair is \emph{contracted}. Every reduced pair is the expansion of exactly one contracted pair. Throughout the paper the length of an equivalence class means the length of a reduced, contracted pair in the class.

The reduced, contracted pairs in a class are obtained from any one of them by interchanging, reversing, negating and alternating, so there are at most $64$ of them. Indeed, reversing and negating commute with expanding. Alternating a pair which has been expanded by $t$ gives the expansion of the alternated pair when $t$ is odd, and changes at most the signs of the two sequences when $t$ is even. When a contracted pair has been expanded by $t$, a subsequent contraction can only divide out a divisor of~$t$.

We now recall the product. If $A;B$ and $C;D$ are complementary pairs of weights $u$ and $v$, then
\begin{equation}\label{eq:product}
F=AC+BD,\qquad G=A^*D-B^*C
\end{equation}
satisfy $FF^*+GG^*=(AA^*+BB^*)(CC^*+DD^*)=uv$~\cite{Craigen2006,CGK2007}. Suppose that, in each of $AC+BD$ and $A^*D-B^*C$, the products of the individual terms all have distinct exponents. Then $F$ and $G$ are ternary, and $F;G$ is a TCP of weight $uv$, which we call the \emph{product} of $A;B$ and $C;D$. A term of $AC$ and a term of $BD$ have the same exponent exactly when $i-j=k-h$, where $i,j,h,k$ are positions of nonzero entries of $A,B,C,D$, respectively, and the same equality describes the coincidences between $A^*D$ and $B^*C$. Within each of the four products the condition is that the number of terms is the product of the numbers of terms of the two factors. These are the two conditions of~\cite[Theorem~2]{CGK2007}. When $A;B$ is first expanded by the length of $C;D$, they hold exactly when one of the two pairs is disjoint, and~\eqref{eq:product} then gives, up to the reversal of $G$, the multiplication of TCP's of~\cite[Theorem~14]{CK2001}.

If a reduced ternary complementary pair cannot be obtained by the multiplication of pairs of smaller weight or shortened by contraction, we say that it is \emph{primitive}~\cite{CK2001}. As in~\cite{CGK2007}, multiplication is understood here in the sense of the product~\eqref{eq:product}. It is convenient to say that a TCP is \emph{decomposable} if it is equivalent to a product of two TCPs of weights greater than one. So a primitive pair is a contracted pair which is not decomposable, and a contracted pair of prime weight is always primitive.

\subsection{Signed differences and matchings}\label{sec:cones}

Fix a weight distribution $(r,s)$ with $r,s\ge2$ and $r+s=w$, and fix the signs $\alpha_1,\ldots,\alpha_r$ and $\beta_1,\ldots,\beta_s$ of the nonzero entries of $A$ and $B$, in the order of their positions. A reduced pair with these signs is determined by the positions
\begin{equation}\label{eq:coords}
0=x_1<x_2<\cdots<x_r=N,\qquad 0=y_1<y_2<\cdots<y_s=N
\end{equation}
of the nonzero entries of $A$ and $B$. We collect the positions other than $0$ in the vector
\[
z=(N,x_2,\ldots,x_{r-1},y_2,\ldots,y_{s-1})\in\R^{w-3},
\]
and we write $\cO$ for the open convex cone of all $z\in\R^{w-3}$ which satisfy the strict inequalities in~\eqref{eq:coords}. An entry of $A$ and an entry of $B$ may be in the same position. Every integer point of $\cO$ gives a pair of sequences with the prescribed signs.

For $i<j$ the difference $x_j-x_i$ is a linear form in $z$, and we give it the sign $\alpha_i\alpha_j$. Similarly $y_j-y_i$ has the sign $\beta_i\beta_j$. Differences which belong to distinct pairs of entries are regarded as distinct, even when their values agree. Let $E_+$ and $E_-$ be the sets of differences of sign $1$ and $-1$. For an integer point $z\in\cO$ and $\lambda>0$, the coefficient of $x^\lambda$ in $AA^*+BB^*$ is the sum of the signs of the differences which take the value $\lambda$ at $z$. We call a point $z\in\cO$, integral or not, a \emph{solution} if this sum is zero for every real $\lambda>0$. The integral solutions are exactly the TCPs with the given signs. Writing $p=\sum_i\alpha_i$ and $q=\sum_j\beta_j$, the identity $\sum_{i<j}\alpha_i\alpha_j=(p^2-r)/2$ gives
\begin{equation}\label{eq:edgecount}
|E_+|-|E_-|=\frac{p^2+q^2-w}{2}.
\end{equation}
So a solution can exist only if $p^2+q^2=w$, and then $|E_+|=|E_-|$. We assume this from now on.

A bijection $\pi\colon E_+\to E_-$ is called a \emph{matching}. Let $D_\pi$ be the integer matrix whose rows are the coefficient vectors of the forms $e-\pi(e)$, $e\in E_+$, and let
\[
\cC_\pi=\{z\in\cO: D_\pi z=0\}.
\]

\begin{lemma}\label{lem:cones}
The set of solutions is the union of the sets $\cC_\pi$ over all matchings $\pi$. Each nonempty $\cC_\pi$ is a relatively open rational polyhedral cone, and its dimension is the nullity of $D_\pi$.
\end{lemma}

\begin{proof}
At a solution the differences of sign $1$ and of sign $-1$ which take a given value can be paired, and the pairings for the different values combine to a matching $\pi$ with $z\in\cC_\pi$. Conversely, at a point of $\cC_\pi$ the two differences of each matched pair take the same value and have opposite signs, so that every sum of signs is zero, even if further coincidences of values occur. The last assertion holds because $\cO$ is open.
\end{proof}

A matching $\pi$ with $\cC_\pi\ne\varnothing$ is a feasible matching in the sense of the proof of~\cite[Theorem~1]{CGGK2006}. In what follows, the term \emph{cone} $\cC_\pi$ refers to a nonempty set arising from a feasible matching. There are only finitely many such cones, irrespective of the length. If $\cC_\pi$ has dimension one, its integer points are the multiples of a single integer vector whose coordinates have greatest common divisor one, that is, the expansions of a single contracted pair. The equations $D_\pi z=0$ prescribe equalities of differences, as for Freiman isomorphisms~\cite{KL2000}. Here, however, the entries carry their signs, and the order within each sequence is fixed.

For example, let $A=1+x^a-x^N$ and $B=1+x^N$, where $0<a<N$. The two differences equal to $N$ have opposite signs. The remaining differences are $a$, with sign $1$, and $N-a$, with sign $-1$. Hence $N=2a$, and contraction gives the pair \texttt{(11-);(101)} of length three. This one equation accounts for the prescribed signs at every length.

\section{Complementary arrays and the rank of a pair}\label{sec:threeterm}

Let $L$ be a free abelian group of finite rank. We write $t^v$ for the monomial with exponent $v\in L$, so that a Laurent polynomial on $L$ is a finite sum $C=\sum_vc_vt^v$, and we put $C^*=\sum_vc_vt^{-v}$. The support of $C$ is the set of $v$ with $c_v\ne0$, and $\Newt(C)$ denotes the convex hull of the support in $L\otimes\R$. For nonzero Laurent polynomials $C$, $D$ with real coefficients we have
\begin{equation}\label{eq:newton}
\Newt(CD)=\Newt(C)+\Newt(D),
\end{equation}
where the right hand side is the Minkowski sum. With $L=\Z^d$ a pair $A$, $B$ with coefficients $0,\pm1$ and $AA^*+BB^*=w$ is a ternary complementary array pair as defined in the Introduction.

\begin{lemma}\label{lem:newton}
Let $C$ be a nonzero Laurent polynomial on $L$ with real coefficients. If $C$ is not a monomial, then the nonzero exponents which occur in $CC^*$ span the same subspace of $L\otimes\R$ as the differences of the points of $\supp C$. Moreover, if $A$, $B$ are nonzero Laurent polynomials on $L$ with real coefficients such that $AA^*+BB^*$ is constant, then $A$ is a monomial if and only if $B$ is a monomial, and otherwise the subspaces which belong to $A$ and to $B$ coincide.
\end{lemma}

\begin{proof}
By~\eqref{eq:newton}, $\Newt(CC^*)=\Newt(C)-\Newt(C)$. This polytope is a point if and only if $C$ is a monomial. Otherwise its vertices are nonzero, they are exponents which occur in $CC^*$, and they span the same subspace as the differences of the points of $\supp C$. All exponents of $CC^*$ are such differences, and this proves the first assertion. For the second, the constant terms of $AA^*$ and $BB^*$ are positive, and their coefficients at every nonzero exponent are opposite. Hence $AA^*$ and $BB^*$ have the same support.
\end{proof}

The dimension of the common subspace of Lemma~\ref{lem:newton} is the rank of the pair $A$, $B$. The rank is zero when $A$ and $B$ are monomials.

\subsection{An irreducibility lemma}

For real $\lambda$ define
\begin{equation}\label{eq:F}
F_\lambda(X,Y)=\lambda-X-X^{-1}-Y-Y^{-1}-XY^{-1}-X^{-1}Y .
\end{equation}
Multiplying by the unit $-XY$ we obtain the polynomial
\begin{equation}\label{eq:P}
P_\lambda(X,Y)=(X+1)Y^2+(X^2-\lambda X+1)Y+X(X+1)=(1+X)(1+Y)(X+Y)-(\lambda+2)XY,
\end{equation}
which belongs to the family studied in~\cite{RZ2012}, and to the family of Boyd recalled in~\cite{BZ2016}.

\begin{lemma}\label{lem:cover}
Let $\lambda>0$ be real, let $m\ge1$ be an integer and let $c,d$ be nonzero complex numbers. Then the Laurent polynomial $F_\lambda(cu^m,dv^m)$ is irreducible in $\C[u^{\pm1},v^{\pm1}]$.
\end{lemma}

\begin{proof}
Replacing $u$ and $v$ by suitable multiples, which is an automorphism of the ring, we may take $c=d=1$. As a quadratic in $Y$ over $\C(X)$ the polynomial $P_\lambda$ has discriminant
\[
D_\lambda(X)=X^4-(2\lambda+4)X^3+(\lambda^2-6)X^2-(2\lambda+4)X+1 .
\]
If $D_\lambda$ were a square in $\C(X)$, it would be the square of a monic quadratic $X^2+aX+b$. Comparing the coefficients of $X^3$, of $X$ and of $X^2$ gives $a=-\lambda-2$, then $b=1$, and then $(\lambda+2)^2+2=\lambda^2-6$, that is, $\lambda=-3$, which is impossible. Hence $P_\lambda$ is irreducible over $\C(X)$. Its coefficients $X+1$, $X^2-\lambda X+1$ and $X(X+1)$ have no common factor, because $X^2-\lambda X+1$ takes the value $\lambda+2\ne0$ at $X=-1$. So $P_\lambda$ is irreducible in $\C[X,Y]$ by Gauss's lemma, and since it is divisible by neither $X$ nor $Y$ it is irreducible in $\C[X^{\pm1},Y^{\pm1}]$ as well.

Let $R=\C[X^{\pm1},Y^{\pm1}]/(P_\lambda)$, which is a domain, and let $K$ be its field of fractions. The curve $P_\lambda=0$ passes through the point $(0,-1)$, where $\partial P_\lambda/\partial Y=-1$. So it has a formal branch $X=t$, $Y=-1+O(t)$ there. This branch gives a homomorphism from $R$ to $\C((t))$, which is injective because its kernel is a prime ideal of $R$ and is not maximal. Thus $K$ is embedded in $\C((t))$ and has a discrete valuation with value $1$ at $X$. The polynomial $T^m-X$ is an Eisenstein polynomial for this valuation, hence irreducible over $K$, and the field $K_1=K(u)$ with $u^m=X$ has degree $m$ over $K$. The curve also passes through $(-1,0)$, where $\partial P_\lambda/\partial X=-1$, and this gives a branch $Y=t$, $X=f(t)=-1+O(t)$. Since $f$ has an $m$th root in $\C[[t]]$, the corresponding embedding of $K$ in $\C((t))$ extends to $K_1$. The valuation of $K_1$ obtained in this way has value $1$ at $Y$, so $T^m-Y$ is an Eisenstein polynomial over $K_1$. Therefore
\begin{equation}\label{eq:degree}
[K(u,v):K]=m^2,\qquad u^m=X,\ v^m=Y.
\end{equation}

Now consider $S=R[u,v]/(u^m-X,\ v^m-Y)$. Because $X$ and $Y$ are units of $R$, the elements $u$ and $v$ are units of $S$, and $S$ is a free $R$-module with basis $u^iv^j$, $0\le i,j<m$. A free module is torsion-free, so $S$ is embedded in its localisation at $R\setminus\{0\}$, which is the field $K(u,v)$ by~\eqref{eq:degree}. Thus $S$ is a domain. Eliminating $X$ and $Y$ we see that $S=\C[u^{\pm1},v^{\pm1}]/(P_\lambda(u^m,v^m))$. So $P_\lambda(u^m,v^m)$ generates a prime ideal and is irreducible, and the same holds for $F_\lambda(u^m,v^m)$, which differs from it by a unit.
\end{proof}

\subsection{The number of nonzero entries and the rank}

\begin{proof}[Proof of Theorem~\ref{thm:threeterm}]
Let $A$ have $r\ge3$ nonzero entries. By Lemma~\ref{lem:newton} the rank of the pair is the dimension of the space spanned by the differences of the points of $\supp A$, which is at most $r-1$. Suppose that it is equal to $k=r-1$. Multiplying $A$ and $B$ by monomials, and negating $A$ if necessary, we may write
\[
 A=1+\sum_{j=1}^k\varepsilon_j t^{a_j},\qquad \varepsilon_j\in\{1,-1\},
\]
where $a_1,\ldots,a_k$ are linearly independent, and by Lemma~\ref{lem:newton} every exponent of $B$ is a rational linear combination of $a_1,\ldots,a_k$. Choose a positive integer $m$ such that all these exponents lie in the lattice with basis $a_1/m,\ldots,a_k/m$, and write $u_j=t^{a_j/m}$. Then $A=1+\sum_{j=1}^k\varepsilon_j u_j^m$, and $B$ is a Laurent polynomial in $u_1,\ldots,u_k$.

For a Laurent polynomial $C$ with complex coefficients let $C^\dagger$ be obtained from $C$ by conjugating the coefficients and inverting the variables, so that $C^\dagger=C^*$ when the coefficients are real. Substituting a complex number of modulus one for a variable commutes with this operation. Let $\zeta=\exp(2\pi i/k)$. For $3\le j\le k$ we substitute for $u_j$ a complex number of modulus one such that $\varepsilon_j u_j^m=\zeta^{j-2}$. The constant term of the polynomial obtained from $A$ is
\[
 h=1+\zeta+\cdots+\zeta^{k-2}=-\zeta^{k-1},
\]
which has modulus one. When $k=2$ no substitution is needed and $h=1$. Let $B_0$ be the polynomial in $u_1,u_2$ obtained from $B$. With $X=\varepsilon_1u_1^m/h$ and $Y=\varepsilon_2u_2^m/h$ the polynomial obtained from $A$ is $h(1+X+Y)$, and so
\[
 B_0B_0^\dagger=w-(1+X+Y)(1+X^{-1}+Y^{-1})=F_{w-3}(X,Y).
\]
Here $w>3$, because $r\ge3$ and $B\neq0$, so the right hand side is irreducible in $\C[u_1^{\pm1},u_2^{\pm1}]$ by Lemma~\ref{lem:cover}. Thus one of $B_0$, $B_0^\dagger$ is a unit. But then both are units, and so is their product, a contradiction.
\end{proof}

\subsection{Arrays whose entries have the same sign}

To prove Theorem~\ref{thm:constsign} we need the following result on real Laurent polynomials.

\begin{theorem}\label{thm:nonpositive}
Let $B\neq0$ be a Laurent polynomial on $L$ with real coefficients such that the coefficient of $BB^*$ at every nonzero exponent is nonpositive. Then the differences of the points of $\supp B$ span a real vector space of dimension at most one.
\end{theorem}

\begin{proof}
Write
\[
BB^*=c-\sum_{v\in D}a_v\,(t^v+t^{-v}),\qquad a_v>0,
\]
where $D$ contains exactly one of $v,-v$ for each nonzero exponent which occurs in $BB^*$. If $D$ is empty, then $B$ is a monomial by~\eqref{eq:newton}. Otherwise let $W$ be the real span of $D$. By Lemma~\ref{lem:newton}, $W$ is also the span of the differences of the points of $\supp B$. Suppose that $d=\dim W\ge2$. We identify $W$ with $\R^d$ and multiply $B$ by a monomial so that $0\in\supp B$, which places $\supp B$ inside $W$. For $\xi\in\R^d$ define the real functions
\[
b(\xi)=\sum_{v\in\supp B}b_v\,e^{\langle v,\xi\rangle},\qquad
h(\xi)=2\sum_{v\in D}a_v\cosh\langle v,\xi\rangle,
\]
where $b_v$ are the coefficients of $B$. Substituting $e^{\langle v,\xi\rangle}$ for $t^v$ in the identity for $BB^*$ gives
\begin{equation}\label{eq:bh}
b(\xi)\,b(-\xi)=c-h(\xi)\qquad(\xi\in\R^d).
\end{equation}
Since $D$ spans $\R^d$, the Hessian $\sum_v2a_v\cosh\langle v,\xi\rangle\,vv^{T}$ of $h$ is positive definite. So $h$ is strictly convex and even, with its unique minimum at $0$, and $h(\xi)\to\infty$ as $|\xi|\to\infty$. At $\xi=0$, \eqref{eq:bh} reads $c-h(0)=b(0)^2\ge0$.

If $c=h(0)$, then $b(\xi)b(-\xi)=h(0)-h(\xi)<0$ for all $\xi\ne0$. Thus $b$ has no zero on $\R^d\setminus\{0\}$, which is connected because $d\ge2$, and so $b$ has constant sign there. But $b(\xi)$ and $b(-\xi)$ have opposite signs, a contradiction.

If $c>h(0)$, consider the level set $\Gamma=\{\xi:h(\xi)=c\}$, which is compact and symmetric under $\xi\mapsto-\xi$. For a unit vector $e$ the function $\rho\mapsto h(\rho e)$ has derivative $2\sum_va_v\langle v,e\rangle\sinh(\rho\langle v,e\rangle)>0$ for $\rho>0$. So it increases strictly from $h(0)<c$ to infinity, and there is a unique $\rho(e)>0$ with $h(\rho(e)e)=c$. By the implicit function theorem $\rho$ is continuous, and $e\mapsto\rho(e)e$ is a homeomorphism from the unit sphere onto $\Gamma$. Hence $\Gamma$ is connected, and the same derivative shows that the gradient of $h$ does not vanish on $\Gamma$. By~\eqref{eq:bh}, $b(\xi)b(-\xi)=0$ on $\Gamma$, so $\Gamma$ is the union of the closed sets $\{\xi\in\Gamma:b(\xi)=0\}$ and $\{\xi\in\Gamma:b(-\xi)=0\}$. These two sets are disjoint. Indeed, if $b(\xi)=b(-\xi)=0$, the gradient of $\xi\mapsto b(\xi)b(-\xi)$ vanishes at $\xi$, while the gradient of $c-h$ does not. The symmetry $\xi\mapsto-\xi$ exchanges the two sets, so both are nonempty, and $\Gamma$ is disconnected, a contradiction. Therefore $d\le1$.
\end{proof}

\begin{proof}[Proof of Theorem~\ref{thm:constsign}]
Replacing $A$ by $-A$ if necessary, we may suppose that all coefficients of $A$ are positive. Then the coefficient of $AA^*$ at a nonzero exponent $v$ is positive when $v$ is a difference of two points of $\supp A$, and it is zero otherwise. We have $B\ne0$, since otherwise $AA^*$ would be constant and $A$ a monomial. So $BB^*$ satisfies the hypothesis of Theorem~\ref{thm:nonpositive}, and by Lemma~\ref{lem:newton} the rank of the pair is at most one. It is not zero, because $A$ is not a monomial.
\end{proof}

\subsection{The signs of the autocorrelation coefficients}

Theorem~\ref{thm:constsign} is the extreme case of a relation between the rank and the signs of the coefficients of $AA^*$. Let $B\ne0$ be a Laurent polynomial on $L$ with real coefficients, and write $BB^*=\sum_vc_vt^v$. Let $V_B^+$ and $V_B^-$ be the subspaces of $L\otimes\R$ spanned by the exponents $v\ne0$ with $c_v>0$ and with $c_v<0$, respectively.

\begin{theorem}\label{thm:signrank}
Let $d$ be the dimension of the space spanned by the differences of the points of $\supp B$. Then
\begin{equation}\label{eq:signrank}
 d\le\dim V_B^++1.
\end{equation}
For every $d\ge1$ there is a Laurent polynomial with coefficients $0,\pm1$ for which equality holds.
\end{theorem}

\begin{proof}
Multiply $B$ by a monomial so that $0\in\supp B$, and replace $L$ by the subgroup generated by $\supp B$, which has rank $d$. Put $V=V_B^+$ and $k=\dim V$. Since $V$ is spanned by elements of $L$, the quotient $M=L/(L\cap V)$ is a free abelian group of rank $d-k$. If $d=k$ there is nothing to prove, so suppose that $d>k$. Let $\varphi$ denote the map $L\to M$ and also the induced homomorphism from Laurent polynomials on $L$ to Laurent polynomials on $M$. Every exponent $v\ne0$ with $c_v>0$ lies in $V$ and is mapped to $0$. Thus the coefficient of $\varphi(BB^*)=\varphi(B)\varphi(B)^*$ at a nonzero exponent of $M$ is a sum of nonpositive coefficients $c_v$, and it is negative as soon as one of them is nonzero. By Lemma~\ref{lem:newton} the nonzero exponents of $BB^*$ span $L\otimes\R$. Their images span $M\otimes\R$, and those images which are nonzero are exponents of $\varphi(B)\varphi(B)^*$. Hence $\varphi(B)$ is not a monomial, and by Lemma~\ref{lem:newton} the differences of the points of its support span the space $M\otimes\R$ of dimension $d-k$. Now Theorem~\ref{thm:nonpositive} gives $d-k\le1$.

For the last assertion let $x,y_1,\ldots,y_k$ be independent variables and put
\[
 C=1+y_1+\cdots+y_k,\qquad B=(1-x)C .
\]
The differences of the points of $\supp B$ span a space of dimension $k+1$, and $BB^*=(2-x-x^{-1})CC^*$. All coefficients of $CC^*$ are positive, so the positive coefficients of $BB^*$ at nonzero exponents are those of $2CC^*$, and their exponents span the $k$ directions of $y_1,\ldots,y_k$. Thus $\dim V_B^+=k$, and equality holds in~\eqref{eq:signrank}.
\end{proof}

\begin{corollary}\label{cor:signrank}
Let $A$, $B$ be nonzero Laurent polynomials on $L$ with real coefficients such that $AA^*+BB^*$ is constant, and let $d$ be the rank of the pair. Then
\begin{equation}\label{eq:signrank2}
 d\le1+\min\{\dim V_A^+,\dim V_A^-\}.
\end{equation}
\end{corollary}

\begin{proof}
We may suppose that $d\ge1$. The coefficients of $AA^*$ and $BB^*$ at every nonzero exponent are opposite, so $V_B^+=V_A^-$. By Lemma~\ref{lem:newton} we may apply~\eqref{eq:signrank} to $A$ and to $B$ with the same $d$.
\end{proof}

Thus a complementary pair of rank $d\ge2$ has at least $d-1$ linearly independent exponents at which the coefficient of $AA^*$ is positive, and at least $d-1$ at which it is negative. Consider the Golay array pair
\[
 A=\begin{pmatrix}1&1\\1&-1\end{pmatrix},\qquad
 B=\begin{pmatrix}1&1\\-1&1\end{pmatrix}.
\]
With $u$ corresponding to the columns and $v$ to the rows its polynomials are $A=1+u+v-uv$ and $B=1+u-v+uv$, and
\[
 AA^*=4+(uv^{-1}+u^{-1}v)-(uv+u^{-1}v^{-1}).
\]
So $d=2$ and $\dim V_A^+=\dim V_A^-=1$, and the bound~\eqref{eq:signrank2} is attained. If the coefficients of $A$ have the same sign, then $V_A^-=\{0\}$ and~\eqref{eq:signrank2} gives $d\le1$ again.

\subsection{Consequences for the cones}

\begin{corollary}\label{cor:threeterm}
Fix the weight distribution $(r,s)$ and the signs. If $r\ge3$, every cone $\cC_\pi$ has dimension at most $r-2$, and similarly for $s$. If one sequence has three nonzero entries, or if the nonzero entries of one sequence all have the same sign, then every nonempty cone $\cC_\pi$ is a ray and the matrix $D_\pi$ has rank $w-4$. In these cases there are only finitely many contracted TCPs with the given distribution and signs.
\end{corollary}

\begin{proof}
Let $\cC_\pi\ne\varnothing$ and let $d\ge1$ be the nullity of $D_\pi$. Choose a basis of the kernel of $D_\pi$ which consists of integer vectors, and arrange it as the columns of an integer matrix $T$ with $w-3$ rows and $d$ columns. We read the rows of $T$ as vectors in $\Z^d$. The row of $N$ is taken for the common last position, the zero vector for the common first position, and the other rows for the remaining positions. With the prescribed signs this defines Laurent polynomials $\widetilde A$, $\widetilde B$ on $\Z^d$. Two entries of the same sequence cannot receive the same vector, since the difference of their positions would then vanish on the kernel of $D_\pi$, contrary to the strict order at a point of $\cC_\pi$. So $\widetilde A$ has $r$ terms and $\widetilde B$ has $s$ terms. The relation $D_\pi T=0$ says that the two differences of every matched pair are equal as vectors, so that their contributions cancel, and
\[
\widetilde A\widetilde A^*+\widetilde B\widetilde B^*=w .
\]
The rows of $T$ span $\Q^d$, so the rank of this array pair is $d$. Theorem~\ref{thm:threeterm} gives the asserted bounds, and $d=1$ when a sequence has three nonzero entries. Theorem~\ref{thm:constsign} gives $d=1$ when the nonzero entries of a sequence have the same sign. For the last assertion, there are only finitely many matchings, and a rational ray contains just one integer point whose coordinates have greatest common divisor one.
\end{proof}

The nonzero entries of a sequence all have the same sign exactly when its sum is $\pm r$. Besides every distribution with a three-term sequence, Corollary~\ref{cor:threeterm} therefore covers the distributions $(2,11)$ at weight $13$ and $(4,13)$ at weight $17$, in which the admissible sums force the shorter sequence to have constant sign, and at weight $16$ the signs of the distribution $(4,12)$ for which the four-term sequence has sum $\pm4$.

The next result bounds the length up to which one must search to obtain at least one pair from each cone $\cC_\pi$. The proof uses the total unimodularity of the incidence matrix of a directed graph~\cite[Chapter~19]{Schrijver1986}. A related bound for ordered sets of real numbers is given in~\cite{Shin2026}.

\begin{theorem}\label{thm:witness}
Suppose that $\cC_\pi$ is nonempty and has dimension $d$. Then $\cC_\pi$ contains a contracted TCP of length at most
\begin{equation}\label{eq:small-witness}
 d\,2^{w-3-d}+1\ \le\ 2^{w-4}+1.
\end{equation}
If $d>1$, the lengths of the contracted pairs in $\cC_\pi$ are unbounded.
\end{theorem}

\begin{proof}
Put $m=w-3$ and $V=\ker D_\pi$, and let $K$ be the set of all $z\in V$ which satisfy~\eqref{eq:coords} with $\le$ in place of $<$. Since $\cC_\pi$ is nonempty, $K$ is the closure of $\cC_\pi$. Every coordinate of a point of $K$ lies between $0$ and $N$, so $K$ is a pointed polyhedral cone. It is generated by its extreme rays, and these span $V$.

We call the forms $x_{i+1}-x_i$ and $y_{j+1}-y_j$ the \emph{gaps}. Consider an extreme ray of $K$ and choose $m-d$ linearly independent rows of $D_\pi$. The gaps which vanish on the ray, together with these rows, must define the line of the ray, since otherwise a point of the ray could be moved slightly in two opposite directions inside $K$. So $d-1$ of the vanishing gaps, together with the $m-d$ chosen rows, form an integer matrix $M$ with $m-1$ rows, $m$ columns and rank $m-1$, whose kernel is the line of the ray. Each gap has a coefficient vector of the form $e_j-e_i$, where $e_i=0$ for the first position, and each row of $D_\pi$ is a sum of two vectors of this form, because it equates two differences. A matrix whose rows are of the form $e_j-e_i$ is totally unimodular~\cite[Chapter~19]{Schrijver1986}, so its square submatrices have determinant $0$ or $\pm1$. Expanding a maximal minor of $M$ by multilinearity in the $m-d$ rows which come from $D_\pi$, we obtain a sum of $2^{m-d}$ such determinants. Hence every maximal minor of $M$ has absolute value at most $2^{m-d}$. The vector of signed maximal minors spans the kernel of $M$. Dividing it by the greatest common divisor of its coordinates we obtain the integer generator of the extreme ray with coprime coordinates, and its coordinate $N$ is at most $2^{m-d}$.

Now choose $d$ linearly independent generators $z_1,\ldots,z_d$ of this kind and put $z=z_1+\cdots+z_d$. Every gap is nonnegative at $z_1,\ldots,z_d$. If one gap vanished at $z$, it would vanish at each $z_i$ and hence on $V$, which is impossible because $\cC_\pi\ne\varnothing$. Thus $z\in\cC_\pi$, and its coordinate $N$ is at most $d\,2^{m-d}$. Contraction can only decrease $N$, and $d\le2^{d-1}$, which gives~\eqref{eq:small-witness}.

For $d>1$ take linearly independent integer points $y,z$ of $\cC_\pi$, and choose $i,j$ with $y_iz_j-y_jz_i\ne0$. The greatest common divisor of the coordinates of $ky+z$, $k=1,2,\ldots$, divides this fixed nonzero integer, while the coordinate $N$ of $ky+z$ tends to infinity. So the lengths of the corresponding contracted pairs are unbounded.
\end{proof}

\begin{corollary}\label{cor:seed}
For a fixed weight $w\ge4$, take all reduced, contracted TCPs of weight $w$ and length at most $2^{w-4}+1$, with the two sequences in either order. At each such pair form all matchings which match differences taking equal values. Then every nonempty cone $\cC_\pi$ at weight $w$ is obtained from one of these matchings.
\end{corollary}

\begin{proof}
Theorem~\ref{thm:witness} gives a contracted pair of the required length in every nonempty cone $\cC_\pi$, and at this pair $\pi$ is one of the matchings.
\end{proof}

It is necessary to include products here. The short pair may be a product even when other pairs in the cone are primitive. We also need all matchings at that pair, since two differences which are equal at one point need not be equal throughout the cone.

\begin{corollary}\label{cor:bound}
If $\cC_\pi$ is a ray, its contracted pair has length at most $2^{w-4}+1$. In particular, by Corollary~\ref{cor:threeterm}, this bound holds for a contracted pair if one sequence has exactly three nonzero entries or if all the nonzero entries of one sequence have the same sign.
\end{corollary}

For the distribution $(3,7)$ the bound is $65$, although the greatest length is $13$. For rank one the same bound follows from Freiman's diameter bound~\cite[Section~5.1]{KL2000}. Corollary~\ref{cor:seed} and Theorem~\ref{thm:criterion} give a finite procedure for deciding Conjecture~\ref{conj:finite} at each weight. The bound is already $4097$ at weight $16$ and $8193$ at weight $17$, however, and in the computations below it is more convenient to determine the cones directly.

\begin{remark}\label{rem:sharp}
The Golay array pair above has four nonzero entries in each array and just one negative entry in each, and its rank is two. Thus neither the hypothesis of three nonzero entries in Theorem~\ref{thm:threeterm} nor the hypothesis on the signs in Theorem~\ref{thm:constsign} can be relaxed to include this example. Putting $u=x$ and $v=x^k$, $k\ge2$, gives contracted pairs of weight $8$ and length $k+2$. They are all products. In~\eqref{eq:product} take $(A;B)=(1;x^k)$ and $(C;D)=(1+x;1-x)$. Then $F=1+x+x^k-x^{k+1}$ and $-x^kG=1+x-x^k+x^{k+1}$.

The proof of Theorem~\ref{thm:threeterm} allows arbitrary real coefficients in $B$. In this case $w$ in the proof is $r$ plus the sum of the squares of the coefficients of $B$.
\end{remark}

\subsection{Sequences with two nonzero entries}

When one sequence has two nonzero entries we can use the factorisation of a trinomial over a real quadratic field. This gives the pair of weight $5$ and rules out the distributions $(2,6)$, $(2,11)$ and $(2,14)$.

\begin{lemma}\label{lem:twoterm}
Let $N\ge1$ and $\varepsilon\in\{1,-1\}$, and let $B$ be a polynomial with integer coefficients $b_i$ and $b_0\ne0$ such that
\[
(1+\varepsilon x^N)(1+\varepsilon x^{-N})+BB^*=2+s,\qquad s=\sum_ib_i^2\ge3 .
\]
Put $K=\Q(\sqrt{s^2-4})$ and $\alpha=(\varepsilon s+\sqrt{s^2-4})/2$, a unit of $K$ of norm $1$.
\begin{enumerate}\setlength{\itemsep}{1pt}
\item[(i)] $N$ is even, and $x^N-\alpha=FG$ with $F,G\in K[x]$ monic of degree $N/2$, where $B=\pm F\bar F$, the bar denoting conjugation of the coefficients in $K$.
\item[(ii)] If $s=3$, then $\varepsilon=1$, $N=2M$ and $B=\pm(x^{2M}\pm x^M-1)$, with independent choices of the signs. So the TCPs of weight $5$ are the expansions of $1+x^2;\,1+x-x^2$, up to equivalence.
\item[(iii)] If $s=6$ or $s=11$, then $\varepsilon=1$, $N=2M$ and $B=\pm(x^{2M}\pm h\,x^M-1)$, where $h=2$ or $h=3$, respectively. In particular there is no TCP with weight distribution $(2,6)$ or $(2,11)$.
\item[(iv)] If $s=14$, then $\varepsilon=-1$, $N=4M$ and $B=\pm Q(\pm x^M)$, where $Q(y)=1+2y+2y^2-2y^3+y^4$. In particular there is no TCP with weight distribution $(2,14)$.
\end{enumerate}
\end{lemma}

\begin{proof}
The coefficient of $(1+\varepsilon x^N)(1+\varepsilon x^{-N})+BB^*$ at the largest exponent which occurs must vanish, so $B$ has degree $N$ and $b_0b_N=-\varepsilon$. Then $BB^*=s-\varepsilon(x^N+x^{-N})$, and with $B^R(x)=x^NB(x^{-1})$ we have
\[
B(x)B^R(x)=-\varepsilon\,\Phi(x^N),\qquad \Phi(y)=y^2-\varepsilon sy+1=(y-\alpha)(y-\bar\alpha).
\]
Since $s\ge3$, the integer $s^2-4$ is not a square. So $K$ is a real quadratic field, and $\alpha,\bar\alpha$ are conjugate units with $\alpha\bar\alpha=1$. The polynomials $x^N-\alpha$ and $x^N-\bar\alpha$ are coprime and have no multiple roots. Let $P$ be an irreducible factor of $B$ over $\Q$ and $f$ an irreducible factor of $P$ over $K$. After conjugating if necessary, $f$ divides $x^N-\alpha$. Then $\bar f$ divides $P$ and $x^N-\bar\alpha$, so $f$ and $\bar f$ are coprime and $P=f\bar f$ up to a constant. Consequently $B=\pm F\bar F$, where $F$ is the monic product of the irreducible factors of $x^N-\alpha$ over $K$ which divide $B$. Comparing degrees, $\deg F=N/2$, and $N$ is even. Let $\nu=F(0)$, and let $F^R(x)=x^{N/2}F(x^{-1})$. The roots of $F^R$ are the reciprocals of the roots of $F$, hence $N$th roots of $1/\alpha=\bar\alpha$, so that $G=\overline{F^R}/\bar\nu$ is a monic factor of $x^N-\alpha$. In the factorisation $-\varepsilon\Phi(x^N)=BB^R=F\bar F\,F^R\,\overline{F^R}$ the polynomials $F$ and $G$ divide $x^N-\alpha$, while $\bar F$ and $F^R$ divide $x^N-\bar\alpha$. This forces $x^N-\alpha=FG$, which is (i).

Before turning to the remaining parts we recall the units of the fields which occur. For $s=3,6,11,14$ the field $K$ is $\Q(\sqrt5)$, $\Q(\sqrt2)$, $\Q(\sqrt{13})$, $\Q(\sqrt3)$, and its fundamental unit $\theta$ is $(1+\sqrt5)/2$, $1+\sqrt2$, $(3+\sqrt{13})/2$, $2+\sqrt3$, respectively. The norm of $\theta$ is $-1$ in the first three cases and $1$ in the last, and every unit of $K$ is of the form $\pm\theta^j$. We also use Capelli's criterion~\cite[Theorem~VI.9.1]{Lang}: the polynomial $x^k-\gamma$ is irreducible over a field $K$ when $\gamma$ is not a $p$th power in $K$ for any prime $p$ dividing $k$, and $\gamma\notin-4K^4$ if $4$ divides $k$.

For (ii) and (iii), $B(1)^2=s+2-(1+\varepsilon)^2$ must be a square, which forces $\varepsilon=1$. In each case $\alpha=\theta^2$. Both $x^M-\theta$ and $x^M+\theta$ are irreducible over $K$ for every $M\ge1$. Indeed, a $p$th root of a unit is a unit, so $\pm\theta=\eta^p$ would give $\eta=\pm\theta^j$ and $jp=1$, which is impossible for a prime $p$. Moreover $\pm\theta\notin-4K^4$, because $-4\eta^4$ is negative in both real embeddings of $K$, whereas $\pm\theta$, having norm $-1$, is positive in one of them. Since $N=2M$ by (i), the monic factors of degree $M$ of $x^N-\alpha=(x^M-\theta)(x^M+\theta)$ are $x^M+\delta\theta$ with $\delta=\pm1$. Hence
\[
B=\pm(x^M+\delta\theta)(x^M+\delta\bar\theta)=\pm(x^{2M}+\delta(\theta+\bar\theta)\,x^M-1),
\]
and $\theta+\bar\theta=1,2,3$ for $s=3,6,11$. For $s=3$ these polynomials are ternary and, together with $1+x^{2M}$, they form pairs equivalent to expansions of $1+x^2;\,1+x-x^2$. For $s=6$ and $s=11$ they have a coefficient $\pm2$ or $\pm3$.

For (iv), $B(1)^2=16-(1+\varepsilon)^2$ forces $\varepsilon=-1$, so that $\alpha=-7+4\sqrt3=-\theta^{-2}$. The element $\alpha$ is negative in both real embeddings of $K$, so it is not a square, and it is not a $p$th power for an odd prime $p$, since $\alpha=\eta^p$ would give $\eta=\pm\theta^j$ with $jp=-2$. On the other hand $\alpha=-4\eta^4$ with $\eta=(\sqrt3-1)/2$. By Capelli's criterion $x^N-\alpha$ is therefore irreducible over $K$ unless $4$ divides $N$, and since it has a factor of degree $N/2$ by (i), we have $N=4M$. The identity $y^4+4\eta^4=(y^2+2\eta y+2\eta^2)(y^2-2\eta y+2\eta^2)$ gives $x^N-\alpha=H(x^M)H(-x^M)$ with $H(y)=y^2+(\sqrt3-1)y+2-\sqrt3$. We show that $H(\pm x^M)$ is irreducible over $K$. The discriminant of $H$ is $-(\sqrt3-1)^2$. Thus a root $\rho$ of $H(\pm y)$ generates the field $K'=K(i)$, and comparing the degrees of a root of $x^M-\rho$ over $K$ and over $K'$ shows that $H(\pm x^M)$ is irreducible over $K$ exactly when $x^M-\rho$ is irreducible over $K'$. Now the norm of $\rho$ from $K'$ to $K$ is $H(0)=\theta^{-1}$. If $\rho=\tau^p$ with $\tau\in K'$ and $p$ prime, then the norm of $\tau$ is a unit of $K$ whose $p$th power is $\theta^{-1}$. It is positive in both embeddings of $K$, being the product of $\tau$ and its complex conjugate. So it equals $\theta^j$ for some $j$, and $jp=-1$, which is impossible. Since $-4=(1+i)^4$ is a fourth power in $K'$, Capelli's criterion shows that $x^M-\rho$ is irreducible over $K'$. The only monic factors of degree $N/2$ of $x^N-\alpha$ over $K$ are therefore $H(\pm x^M)$, and (i) gives $B=\pm H(\pm x^M)\bar H(\pm x^M)=\pm Q(\pm x^M)$, which has coefficients $\pm2$.
\end{proof}

The pairs $1-x^{4M};\,Q(x^M)$ are complementary pairs with integer entries, so the hypothesis that $B$ is ternary cannot be dropped from the last assertion of the lemma.

\begin{remark}\label{rem:twoterm-reduction}
The lemma also reaches certain sequences with three nonzero entries. If $A=1+\varepsilon x^M-x^{2M}$ with $\varepsilon\in\{1,-1\}$, the two differences equal to $M$ have opposite signs, and $AA^*=3-x^{2M}-x^{-2M}=1+(1-x^{2M})(1-x^{-2M})$. Hence, whenever $A;B$ is complementary of weight $w$, the pair $1-x^{2M};B$ is complementary of weight $w-1$. This is the only form of a three-term sequence in which two of the three differences $a$, $N-a$, $N$ are equal and have opposite signs, and it is the expanded three-term sequence of the pair of weight $5$. At weight $10$ it cannot occur, because weight $9$ is not admissible. At weight $17$ the resulting pair would have weight distribution $(2,14)$, which part~(iv) excludes.
\end{remark}

\section{The search for the cones}\label{sec:enum}

We now describe how to find all the cones $\cC_\pi$ for given signs without examining every matching. Fix a weight distribution $(r,s)$ and signs with $p^2+q^2=w$. It is convenient to work with the gaps between consecutive nonzero entries,
\[
g=(a_1,\ldots,a_{r-1},b_1,\ldots,b_{s-1})\in\R^{w-2},\qquad x_i=a_1+\cdots+a_{i-1},\quad y_j=b_1+\cdots+b_{j-1},
\]
subject to the condition $\sum_ia_i=\sum_jb_j$ of Lemma~\ref{lem:span}. The map $g\mapsto z$ is a linear isomorphism from this hyperplane onto $\R^{w-3}$ which carries the vectors with positive coordinates onto $\cO$, and every difference becomes a sum of consecutive gaps. The closed cone
\[
K_0=\{g\in\R^{w-2}:\ g\ge0,\ \textstyle\sum_ia_i=\sum_jb_j\}
\]
has dimension $w-3$, and its extreme rays are generated by the vectors with a single $a_i=1$, a single $b_j=1$ and all other coordinates zero.

\subsection{The algorithm}

The equations imposed at any stage of the search define a rational subspace $V$ of the hyperplane. We represent the cone $K$ of the nonnegative vectors of $V$ by the integer vectors with coprime coordinates on its extreme rays, which we call its generators. We require all gaps to be positive. This is possible if and only if every coordinate is positive in at least one generator, since we can add the generators, and in this case $K$ spans $V$. Two differences are then equal on $V$ if and only if they are equal at all the generators.

We group together the differences which are equal on $V$, and we call the sum of the signs in a group its \emph{residual}. Groups with residual zero are omitted. If no group remains, every point of $K$ with positive coordinates is a solution, and we call $K$ a \emph{terminal cone}. Otherwise, by~\eqref{eq:edgecount}, there is a group $P$ of positive residual. At a solution the common value of the differences of $P$ must be equal to that of some group $Q$ of negative residual. For each such $Q$ we form the section of $K$ on which the two values are equal. We retain the sections which contain a point with positive coordinates, and we repeat the procedure on each of them. The roles of the two signs may be interchanged, and in practice we choose a group with the fewest possible partners.

The values of distinct groups are distinct linear forms on $V$. Each retained section therefore has dimension one less than $K$, and the search ends after at most $w-4$ sections along any branch, independently of the lengths of the pairs.

The sections are computed exactly. For a new equation $h=0$, where the linear form $h$ is not zero on $V$, the section of $K$ is generated by the old generators with $h=0$ together with the vectors $h(u)v-h(v)u$, where $u,v$ are old generators with $h(u)>0>h(v)$. A nonzero nonnegative vector of a subspace generates an extreme ray of the cone of its nonnegative vectors exactly when its set of nonzero coordinates is minimal. The vectors obtained are therefore filtered by this criterion and divided by the greatest common divisor of their coordinates. If $h$ has the same sign at all old generators, the section contains no point with positive coordinates and is discarded.

\begin{lemma}\label{lem:coverage}
Every solution lies in a terminal cone, and every point with positive coordinates of a terminal cone is a solution.
\end{lemma}

\begin{proof}
A solution in a cone which is not terminal belongs to at least one of the sections just described, and repetition leads to a terminal cone. Conversely, at a point with positive coordinates of a terminal cone the differences which take a given value form a union of groups, each of residual zero.
\end{proof}

Here and below we identify gaps and positions by the linear isomorphism above. At a terminal cone we may match the differences within each group, since the residuals vanish. Its points with positive coordinates therefore lie in one cone $\cC_\pi$, and in particular the bounds of Corollary~\ref{cor:threeterm} apply to terminal cones. In the other direction we have the following result.

\begin{lemma}\label{lem:transfer}
Let $T_1,\ldots,T_k$ be the terminal cones. For every nonempty cone $\cC_\pi$ there is an index $i$ such that $\cC_\pi$ is contained in the linear span of $T_i$. In particular $\dim\cC_\pi\le\max_i\dim T_i$, and if $\dim\cC_\pi=\dim T_i$ for this index, then $\cC_\pi$ and $T_i$ have the same linear span.
\end{lemma}

\begin{proof}
Let $V$ be the kernel of $D_\pi$. By Lemma~\ref{lem:cones} the set $\cC_\pi$ is nonempty and relatively open in $V$, and by Lemma~\ref{lem:coverage} it is covered by the subspaces $V\cap\operatorname{span}T_i$. A nonempty relatively open subset of a real vector space is not covered by finitely many proper subspaces, so one of these subspaces is equal to $V$.
\end{proof}

Lemma~\ref{lem:transfer} is what turns a finite computation into a statement about all lengths. If every terminal cone is a ray, then every cone $\cC_\pi$ is a ray, and every TCP with the given signs is an expansion of the contracted pair on one of finitely many rays.

\subsection{Arithmetic and verification}

By the argument of Theorem~\ref{thm:witness}, the generator of an extreme ray which is met after $k$ equations have been imposed has all its positions, and hence all its gaps, at most $2^k\le2^{w-4}$. This is at most $64$ at weight $10$ and $512$ at weight $13$, and the largest values of $N$ met in these computations are $56$ and $352$. The vectors $h(u)v-h(v)u$ then have coordinates at most $2^{2w-7}$, so all quantities fit comfortably into signed $64$-bit integers. The programs for weights $10$ and $13$ nevertheless use $128$-bit intermediates with checked conversions, or assert the stated bounds while running. No floating-point computation is used for the cones, the ranks or the cancellation of the differences.

For each weight distribution at weights $10$ and $13$ we used two independently written programs. At weight $10$ one program used C\texttt{++} and the other used Python with arbitrary precision integers. At weight $13$ both programs used C\texttt{++}. One considered all admissible sign words and the other reduced them by independent reversals. The programs differed in the order of branching and in the computation of the sections. We compared the unions of their terminal cones by exact containment tests.

For each terminal cone we recomputed the rank over $\Q$ and checked that its generators have nonnegative coordinates and that their sum is strictly positive in every coordinate. We grouped differences that agree on all the generators and verified that the sum of the signs in each group is zero. On each ray we divided the coordinates by their greatest common divisor and evaluated the autocorrelations of the resulting pair directly. We then reduced the pairs by equivalence.

For all five weights, completeness rests on Lemmas~\ref{lem:coverage} and~\ref{lem:transfer} and on the correct execution of the cone enumerations. At weights $10$, $13$ and $16$ two different programs gave the same union of terminal cones for each weight. At weights $17$ and $20$ we carried out one cone enumeration per weight. The checks of the saved results do not retrace every discarded branch. An independent enumeration by supports and signs for all five weights recovers the same classes up to length $35$ (Section~S5 of the supplementary material). Table~\ref{tab:summary} summarises the enumerations in Sections~\ref{sec:ten}--\ref{sec:nextweights}. The supplementary material gives the details of the checks for all five weights.

\begin{table}[htbp]
\centering\small
\begin{tabular}{@{}rcr>{\raggedright\arraybackslash}p{0.42\linewidth}r@{}}\toprule
Weight & $(r,s)$ & Cases & Terminal cones & Primitive pairs\\\midrule
10 & $(3,7)$ & 52 & 16 rays & 3\\
10 & $(5,5)$ & 52 & 142 rays, 48 cones of dimension two & 5\\[2pt]
13 & $(2,11)$ & 84 & none & 0\\
13 & $(3,10)$ & 56 & none & 0\\
13 & $(4,9)$ & 44 & 2 rays & 2\\
13 & $(5,8)$ & 43 & none & 0\\
13 & $(6,7)$ & 53 & 12 rays & 5\\[2pt]
16 & $(4,12)$ & 532 & 2 rays & 1\\
16 & $(6,10)$ & 330 & 6 rays & 2\\
16 & $(8,8)$ & 388 & 248 rays, 219 cones of dimension two, 24 cones of dimension three & 12\\[2pt]
17 & $(3,14)$ & 1001 & none & 0\\
17 & $(4,13)$ & 462 & none & 0\\
17 & $(5,12)$ & 765 & none & 0\\
17 & $(6,11)$ & 362 & none & 0\\
17 & $(7,10)$ & 572 & 8 rays & 4\\
17 & $(8,9)$ & 536 & 16 rays & 8\\\bottomrule
\end{tabular}
\caption{The enumerations at weights $10$ to $17$. A case is a pair of sign words with first entries $1$, last entries of opposite signs and admissible sums. At weights $13$, $16$ and $17$ the cases are reduced by independent reversals. We count distinct terminal cones within each case. The counts are those of the C\texttt{++} program at weight $10$ and of the first program at each of weights $13$ and $16$.}\label{tab:summary}
\end{table}

\section{Products, finiteness and growth}\label{sec:criterion}

A single pair is often recognised as a product directly from its supports. To decide finiteness we need a test on a whole cone. We show how the positions in the two factors can be recovered from the positions in the first sequence of their product.

\subsection{The subspaces \texorpdfstring{$\cL_\tau$}{L}}

\begin{theorem}\label{thm:products}
Fix the weight distribution $(r,s)$ and the signs. There is a finite list of rational linear subspaces $\cL_\tau\subseteq\R^{w-3}$, which can be computed from $(r,s)$ and the signs, such that an integer point $z\in\cO$ is a decomposable TCP if and only if $z$ lies in one of the subspaces $\cL_\tau$. For each $\tau$ the positions of the nonzero entries of the factors are integral linear forms in~$z$.
\end{theorem}

\begin{proof}
Consider a product $F;H$, where $F=AC+BD$ and $H=A^*D-B^*C$, of pairs $A;B$ and $C;D$ of weights greater than one whose product is $w$. Replacing $(A,B,C,D)$ by $(x^{-i}A,x^{-j}B,x^iC,x^jD)$ leaves $F$ unchanged and multiplies $H$ by $x^{i+j}$, so we may assume that $A;B$ is reduced. Let $M$ be the position of the last nonzero entries of $A$ and $B$, which is the same for both by Lemma~\ref{lem:span} when the weight of $A;B$ is greater than two, and is $0$ when it is two. Put $A^R=x^MA^*$ and $B^R=x^MB^*$, which are the reversed sequences, and $G=x^MH=A^RD-B^RC$. A common shift of $C$ and $D$ makes the smaller of the positions of their first nonzero entries equal to zero. Then the first nonzero entries of both $F$ and $G$ are in position $0$, because no cancellation occurs in a product. So $F;G$ is reduced, and it is given by a point $z$ of $\cO$ as in~\eqref{eq:coords}.

Let $r_A,r_B,r_C,r_D$ be the weights of the four sequences, so that
\[
 r=r_Ar_C+r_Br_D,\qquad s=r_Ar_D+r_Br_C.
\]
We fix these weights, the signs of the four sequences, and a matching for each of the two factors as in Section~\ref{sec:cones}. For a factor of weight two there is nothing to match. In the second factor the positions of the first nonzero entries of $C$ and $D$ are kept as separate unknowns, since the equations of a matching concern only differences within each sequence. We write $A_i$ for the $i$th nonzero term of $A$ in increasing order of exponent, and similarly for $B,C,D$. Put $A_i^R=x^M A_i^*$ and $B_i^R=x^M B_i^*$. Thus the index refers to the term before reversal. Let $\Phi$ assign the terms $A_iC_j$ and $B_iD_j$ bijectively to the $r$ nonzero entries of $F$, and let $\Psi$ assign the terms $A_i^RD_j$ and $-B_i^RC_j$ bijectively to the $s$ nonzero entries of $G$. In both cases the entries are numbered in increasing order of position and the assignments must preserve signs. Each choice of these data is called a \emph{type} $\tau$. There are only finitely many types.

Write $u_i,v_i,p_j,q_j$ for the positions of the nonzero entries of $A,B,C,D$, with $u_1=v_1=0$. The positions in $F$ determine the positions in the factors by
\begin{equation}\label{eq:reconstruct}
p_j=x_{\Phi(A_1C_j)},\quad q_j=x_{\Phi(B_1D_j)},\quad u_i=x_{\Phi(A_iC_1)}-x_{\Phi(A_1C_1)},\quad v_i=x_{\Phi(B_iD_1)}-x_{\Phi(B_1D_1)},
\end{equation}
which are integral linear forms in $z$. The order of the $p_j$ is the order of the entries $\Phi(A_1C_j)$ of $F$, and similarly for $q_j$, $u_i$ and $v_i$. So it depends on $\tau$ alone, and we discard the types for which these lists are not increasing. We also discard the types in which neither $A_1C_1$ nor $B_1D_1$ is assigned to the first entry of $F$. For the remaining types the positions in the factors are nonnegative and strictly increasing at every $z\in\cO$.

Let $\cL_\tau$ be the subspace defined by the equation $u_{r_A}=v_{r_B}$, whose two sides are equal to $M$, by the equations
\[
\begin{aligned}
u_i+p_j&=x_{\Phi(A_iC_j)}, & v_i+q_j&=x_{\Phi(B_iD_j)},\\
M-u_i+q_j&=y_{\Psi(A_i^RD_j)}, & M-v_i+p_j&=y_{\Psi(-B_i^RC_j)},
\end{aligned}
\]
and by the equations of the two chosen matchings, all expressed in $z$ by means of~\eqref{eq:reconstruct}. For an integer point $z\in\cL_\tau\cap\cO$ the formulas~\eqref{eq:reconstruct}, with the signs of $\tau$, define ternary sequences $A,B,C,D$. The equations of the matchings make $A;B$ and $C;D$ complementary, and the remaining equations place every term of the two products at a different entry of $F$ or of $G$, with the prescribed sign. So $z$ is a product. Conversely every product, reduced as above, has a type $\tau$ with $z\in\cL_\tau$.

It remains to see that a decomposable pair is itself a product when it is reduced, that is, that the set of reduced products is closed under the operations of Theorem~\ref{thm:equiv}. Negating $H$ corresponds to the factors $(A,-B;C,-D)$, interchanging $F$ and $H$ corresponds to $(A^*,-B^*;D,C)$, and interchanging the two factors replaces $F;H$ by $F;-H^*$. Combined with $(A^*,B^*;C^*,D^*)$ and $(-A,-B;C,D)$ this gives independent reversal and negation of $F$ and of $H$. Alternating is the substitution of $-x$ for $x$ in all four factors, the shifts $x^iF;x^jH$ come from $(A,x^{i-j}B;x^iC,x^jD)$, and expansion is immediate. If all the positions of a reduced product are divisible by $t$, then by~\eqref{eq:reconstruct} so are all the positions in the factors, and contracting the factors gives the contracted pair as a product. None of these operations creates coincidences among the terms.
\end{proof}

\begin{corollary}\label{cor:infinite}
If a cone $\cC_\pi$ of dimension at least two contains a TCP which is not decomposable, then there are infinitely many inequivalent primitive TCPs of weight $w$.
\end{corollary}

\begin{proof}
Let $z\in\cC_\pi$ be a TCP which is not decomposable, so that $z$ lies in none of the subspaces $\cL_\tau$, and choose an integer point $y\in\cC_\pi$ which is not a multiple of $z$. The points $z+ky$, $k=1,2,\ldots$, lie in $\cC_\pi$ and on distinct rays. The line through them meets each $\cL_\tau$ at most once, since two common points would put first $y$ and then $z$ into $\cL_\tau$. Hence all but finitely many of the pairs $z+ky$ are not decomposable. Their contractions are primitive and lie on distinct rays, and an equivalence class contains only finitely many reduced, contracted pairs.
\end{proof}

\begin{proof}[Proof of Theorem~\ref{thm:criterion}]
Suppose that every nonempty cone $\cC_\pi$ of dimension at least two is contained in some $\cL_\tau$. Then by Theorem~\ref{thm:products} every primitive pair lies in a cone $\cC_\pi$ of dimension one. There are finitely many of these, and each contains one contracted pair. Conversely, suppose that $\cC_\pi$ has dimension at least two and is contained in no $\cL_\tau$. Then the relatively open set $\cC_\pi$ is not covered by the finitely many proper subspaces $\cL_\tau\cap\ker D_\pi$ of the kernel of $D_\pi$. So it contains a rational point outside all of them, and after multiplying by a common denominator Corollary~\ref{cor:infinite} applies. To decide the condition we have only finitely many weight distributions, signs, matchings and types to consider. Whether $\cC_\pi$ is nonempty is a question of rational linear programming, since by homogeneity the strict inequalities may be replaced by the requirement that every gap is at least one, and whether the kernel of $D_\pi$ is contained in $\cL_\tau$ is a matter of comparing ranks.
\end{proof}

Theorem~\ref{thm:criterion} gives a finite procedure at each weight, although the number of types may be large. For prime weights there are no types at all, and for the composite weights considered here we shall see in Section~\ref{sec:equal} that two systems of equations suffice.

\subsection{The growth of the number of primitive pairs}

Fix a weight $w>2$. Let $D$ be the largest dimension of a nonempty cone $\cC_\pi$ which is contained in no subspace $\cL_\tau$, where $\cL_\tau$ runs over the subspaces for the same weight distribution and signs, and put $D=0$ if there is no such cone. Let $P_w(n)$ be the number of inequivalent primitive TCPs of weight $w$ and length at most $n$.

\begin{theorem}\label{thm:growth}
If $D\le1$, there are only finitely many inequivalent primitive TCPs of weight $w$. If $D\ge2$, there are constants $c_1,c_2>0$ and $n_0$ such that
\begin{equation}\label{eq:primitive-growth}
 c_1n^D\le P_w(n)\le c_2n^D\qquad(n\ge n_0).
\end{equation}
\end{theorem}

\begin{proof}
A primitive pair lies in a cone $\cC_\pi$, and this cone is contained in no $\cL_\tau$, since otherwise the pair would be decomposable by Theorem~\ref{thm:products}. If $D\le1$ these cones are rays, and each of them contains one contracted pair.

Let $D\ge2$. For the upper bound consider such a cone, of dimension $d\le D$. There are $d$ coordinates of $z$ whose values determine the points of the kernel of $D_\pi$, and for a pair of length at most $n$ every coordinate is an integer between $0$ and $n-1$. So the cone contains at most $n^d\le n^D$ pairs of length at most $n$, and there are finitely many cones.

For the lower bound fix a cone $\cC_\pi$ of dimension $D$ which is contained in no $\cL_\tau$, and choose $D$ linearly independent integer points $z_1,\ldots,z_D$ in it. Let $M$ be the sum of their coordinates $N$. For integers $1\le k_i\le T$ the point $z(k)=k_1z_1+\cdots+k_Dz_D$ lies in the cone and has $N\le MT$. The number of vectors $k=(k_1,\ldots,k_D)$ whose coordinates have a common divisor greater than one is at most
\[
 \sum_{m=2}^T\lfloor T/m\rfloor^D\le T^D\sum_{m=2}^{\infty}m^{-2}<\tfrac34T^D,
\]
so at least $T^D/4$ of the vectors $k$ have coprime coordinates. Each subspace $\cL_\tau$ meets the kernel of $D_\pi$ in a proper subspace, which contains at most $T^{D-1}$ of the points $z(k)$. So if there are $\ell$ subspaces $\cL_\tau$ and $T\ge8\ell$, at least $T^D/8$ of the points $z(k)$ have coprime $k$ and lie in no $\cL_\tau$. Two such points lie on different rays, because $z_1,\ldots,z_D$ are linearly independent. Their contractions are therefore distinct contracted pairs of length at most $MT+1$. They lie in no $\cL_\tau$, so they are primitive. Since an equivalence class contains at most $64$ reduced, contracted pairs, we obtain $P_w(MT+1)\ge T^D/512$ for $T\ge8\ell$, and the lower bound in~\eqref{eq:primitive-growth} follows.
\end{proof}

Thus, when there are infinitely many inequivalent primitive pairs of weight $w$, their number grows like a power of the length, and the exponent $D$ is determined by the same finite computation as in Theorem~\ref{thm:criterion}.

\begin{corollary}\label{cor:prime}
Let $w>2$ be a prime weight. Either every primitive TCP of weight $w$ has length at most $2^{w-4}+1$, or $P_w(n)$ has order $n^D$ for some integer $D\ge2$. In particular, a contracted TCP of prime weight $w$ and length greater than $2^{w-4}+1$ would show that there are infinitely many inequivalent primitive TCPs of that weight.
\end{corollary}

\begin{proof}
At a prime weight there are no subspaces $\cL_\tau$. If $D\le1$ every cone $\cC_\pi$ is a ray and Corollary~\ref{cor:bound} applies. If $D\ge2$ we apply Theorem~\ref{thm:growth}.
\end{proof}

\subsection{The formulation in terms of arrays}

Products of complementary array pairs on a lattice $L$ are defined by~\eqref{eq:product} as before, the requirement being that the products of the individual terms have distinct exponents.

\begin{corollary}\label{cor:arrays}
Let $w>2$. There are only finitely many inequivalent primitive TCPs of weight $w$ if and only if every ternary complementary array pair of weight $w$ and rank at least two is, after multiplication of its two arrays by monomials, a product of two complementary array pairs of weights greater than one.
\end{corollary}

\begin{proof}
Let $A$, $B$ be an array pair of weight $w$ and rank $d\ge2$ on $L$. We may suppose that both supports contain $0$ and that $L$ is generated by the two supports, so that $L$ has rank $d$. Let $c\colon L\otimes\R\to\R$ be a linear functional which is injective on the union of the two supports and on the set of differences of its points. Then $c$ orders the two supports. Replacing each monomial $t^v$ by $x^{c(v)}$ we obtain a pair with real exponents which is still complementary, and by the argument of Lemma~\ref{lem:span} the difference between the largest and the smallest exponent is the same in both. Reading the signs in the order given by $c$, and subtracting the smallest value of $c$ on each support, we obtain a point $z_c$ of $\cO$ which is a solution. For each nonzero $v\in L$ the sum of the signs of the differences equal to $v$ as vectors is zero. So the differences of sign $1$ can be matched with differences of sign $-1$ which are equal to them as vectors, and this matching $\pi$ satisfies $D_\pi z_c=0$. The functionals which induce the same orders as $c$ form a nonempty open cone $U$, and the same matching serves for all of them. The map $c\mapsto z_c$ is linear and injective, because the two supports span $L\otimes\R$. So the points $z_c$, $c\in U$, form a relatively open subset of a subspace of dimension $d$, and they lie in $\cC_\pi$.

Suppose now that there are only finitely many inequivalent primitive pairs. By Theorem~\ref{thm:criterion}, $\cC_\pi$ is contained in a subspace $\cL_\tau$. Every equation which defines $\cL_\tau$ is a linear relation among the coordinates of $z$, and it holds at $z_c$ for all $c\in U$. Hence the same relation holds among the corresponding points of the supports, as vectors of $L$. Thus the formulas~\eqref{eq:reconstruct} define positions in $L$ for the factors, and exactly as in the proof of Theorem~\ref{thm:products} they give complementary array pairs of weights greater than one whose product is the given pair, up to multiplication by monomials.

Conversely, suppose that every array pair of weight $w$ and rank at least two is a product in this sense, and let $\cC_\pi$ be a cone of dimension $d\ge2$. The construction in the proof of Corollary~\ref{cor:threeterm} gives an array pair of rank $d$ on $\Z^d$, with matrix $T$, and for $c\in\R^d$ with $Tc\in\cC_\pi$ the functional defined by $c$ maps this array pair to the point $Tc$. By hypothesis the array pair is a product of two array pairs. On a nonempty open set $U'$ of such $c$ the functional is injective on the exponents of the four factors and of the products of their terms, and it induces a fixed order on them. For rational $c\in U'$ a suitable multiple of $Tc$ is a TCP which is a product, so that $Tc$ lies in the union of the subspaces $\cL_\tau$ by Theorem~\ref{thm:products}. The rational points are dense in $U'$ and the union is closed. It therefore contains the relatively open subset $T(U')$ of the kernel of $D_\pi$, so that one of the subspaces $\cL_\tau$ contains $\cC_\pi$, and Theorem~\ref{thm:criterion} gives finiteness.
\end{proof}

Jedwab and Parker~\cite{JP2007} and Fiedler, Jedwab and Parker~\cite{FJP2008} obtain Golay sequences from Golay complementary arrays by reducing the dimension. In the present setting Corollary~\ref{cor:arrays} shows that Conjecture~\ref{conj:finite} is equivalent to the assertion that every ternary complementary array pair of rank at least two is a product.

\subsection{Conjoint pairs}\label{sec:equal}

For a weight distribution $(m,m)$ let
\[
 \E=\{z:x_i=y_i\ (1\le i\le m)\},\qquad
 \RR=\{z:x_i=N-y_{m+1-i}\ (1\le i\le m)\}.
\]
A reduced pair is conjoint when $z\in\E$, and it becomes conjoint on reversing one of its sequences when $z\in\RR$. We recall the weight-doubling trick of~\cite{CK2001}.

\begin{lemma}[{\cite[Lemmas~11 and~12]{CK2001}}]\label{lem:conjoint}
If $F;G$ is a disjoint $\TCP(n,w)$, then $F+G;F-G$ is a conjoint $\TCP(n,2w)$. If $F;G$ is a conjoint $\TCP(n,2w)$, then $(F+G)/2;(F-G)/2$ is a disjoint $\TCP(n,w)$.
\end{lemma}

The first part of the lemma is the product of $(1);(1)$ with $G;F$. The following form of this correspondence will be used at weights $10$, $16$ and $20$.

\begin{lemma}\label{lem:supportproduct}
Let $w>2$ be even, and suppose that in every factorisation $w=uv$ into two admissible weights greater than one, one of the factors is $2$ or $4$. Then a reduced TCP of weight $w$ is decomposable if and only if it is conjoint, or becomes conjoint when one of its sequences is reversed. In the notation of~\eqref{eq:coords}, this means that the pair has weight distribution $(w/2,w/2)$ and $z\in\E\cup\RR$.
\end{lemma}

\begin{proof}
A TCP of weight $2$ consists of two sequences with a single nonzero entry. A TCP of weight $4$ has two nonzero entries in each sequence, and they are the same distance apart by Lemma~\ref{lem:span}. In both cases the supports of the two sequences are $i+S$ and $j+S$, where $S=\{0,h\}$ and $h=0$ for weight $2$, and we have $-S=S-h$. Take this pair as the first factor in~\eqref{eq:product}, and let $S_C$, $S_D$ be the supports of the sequences of the second factor. Since no two terms coincide, the supports of $F$ and $G$ are
\[
(i+S+S_C)\cup(j+S+S_D),\qquad
(-i-h+S+S_D)\cup(-j-h+S+S_C),
\]
and a shift by $i+j+h$ carries the second onto the first. So the product is conjoint after shifting. Interchanging the two factors replaces $F;G$ by $F;-G^*$, which becomes conjoint when its second sequence is reversed. For reduced pairs, the property of being conjoint after a possible reversal of one sequence is preserved by the operations of Theorem~\ref{thm:equiv}. This proves that a decomposable pair has the stated form.

Conversely, let $A;B$ be a conjoint reduced TCP of weight $w$. By Lemma~\ref{lem:conjoint} the pair $(A-B)/2;(A+B)/2$ is a disjoint TCP of weight $w/2>1$, and its product with $(1);(1)$ is $A;B$. If the pair becomes conjoint when $B$ is reversed, we apply this to $A;B^*$.
\end{proof}

The hypothesis holds for $w=2m$ when $m$ is an odd prime, since the factors must be $2$ and $m$. For $w=16$ the possibilities are $2\cdot8$ and $4\cdot4$, and for $w=20$ they are $2\cdot10$ and $4\cdot5$. Suppose that a terminal cone of Section~\ref{sec:enum} is contained in $\E$ or in $\RR$. Then its integer points with positive gaps are decomposable by Lemmas~\ref{lem:coverage} and~\ref{lem:supportproduct}. By homogeneity and density the cone is contained in the union of the subspaces $\cL_\tau$ of Theorem~\ref{thm:products}, and hence in one of them, so that the condition of Theorem~\ref{thm:criterion} can be tested on $\E$ and $\RR$ alone.

\section{Weight ten}\label{sec:ten}

At weight $10$ the sums of the two sequences satisfy $p^2+q^2=10$, so $p,q\in\{\pm1,\pm3\}$ and both sequences have odd weight. By Lemma~\ref{lem:span} the possible weight distributions are $(3,7)$ and $(5,5)$. The only factorisation is $10=2\cdot5$, so Lemma~\ref{lem:supportproduct} applies.

\begin{theorem}\label{thm:ten}
Up to equivalence there are exactly eight primitive TCPs of weight $10$, and they are given in Table~\ref{tab:ten}. Three of them have weight distribution $(3,7)$ and five have $(5,5)$, and their lengths are $7,8,9,9,11,12,13,14$. For $(3,7)$ every cone $\cC_\pi$ is a ray. For $(5,5)$ every cone $\cC_\pi$ has dimension at most two, and every cone of dimension two is contained in $\E$ or in $\RR$.
\end{theorem}

\begin{table}[htbp]
\centering\small
\begin{tabular}{@{}rcll@{}}\toprule
$n$ & $(r,s)$ & $A$ & $B$\\\midrule
7 & $(3,7)$ & \texttt{1010001} & \texttt{111--1-}\\
9 & $(3,7)$ & \texttt{10000010-} & \texttt{11011-0-1}\\
13 & $(3,7)$ & \texttt{1000000000011} & \texttt{1001-100010--}\\
8 & $(5,5)$ & \texttt{10110-01} & \texttt{11000-1-}\\
9 & $(5,5)$ & \texttt{100--00-1} & \texttt{10100011-}\\
11 & $(5,5)$ & \texttt{1000-01-001} & \texttt{1110000001-}\\
12 & $(5,5)$ & \texttt{10000-10-001} & \texttt{11100000001-}\\
14 & $(5,5)$ & \texttt{1-00000-000011} & \texttt{1000100001010-}\\
\bottomrule
\end{tabular}
\caption{The primitive TCPs of weight $10$. Here $n$ is the length and $r$, $s$ are the weights of $A$ and $B$. All eight pairs appear in \cite[Table~I]{CK2001} and in \cite[Table~3]{CGGK2006}.}\label{tab:ten}
\end{table}

\begin{proof}
We restrict our attention to pairs in which both sequences start with $1$. The last entries have opposite signs and $p^2+q^2=10$, which leaves $52$ pairs of sign words for each weight distribution.

For $(3,7)$ there are eight gaps subject to one equation, and $24$ signed differences, twelve of each sign. The search of Section~\ref{sec:enum}, in the C\texttt{++} program, visits $7\,860$ cones and considers $142\,636$ sections, and it gives $16$ rays and no other terminal cone. By Lemma~\ref{lem:transfer} these rays account for all TCPs with weight distribution $(3,7)$. Reduction by equivalence gives three pairs, which lie on $4$, $4$ and $8$ of the rays. By Lemma~\ref{lem:supportproduct} a decomposable pair of weight $10$ has weight distribution $(5,5)$, so the three pairs are primitive.

For $(5,5)$ each pair of sign words gives ten differences of either sign, and the initial cone has dimension seven. The search visits $23\,529$ cones and considers $236\,068$ sections. It gives $142$ rays and $48$ cones of dimension two. On testing the generators we find that each of these $48$ cones is contained in $\E$ or in $\RR$, and that $62$ of the rays lie in $\E\cup\RR$. By Lemma~\ref{lem:transfer} every cone $\cC_\pi$ has dimension at most two, and a cone of dimension two has the same linear span as a terminal cone of dimension two, so it is contained in $\E$ or in $\RR$. By Lemma~\ref{lem:supportproduct} a primitive pair lies outside $\E\cup\RR$, and so it lies on one of the remaining $80$ rays. These fall into five classes of $16$ rays each, which are the five pairs of Table~\ref{tab:ten}.

The Python program gives the same $16$ rays for $(3,7)$. For $(5,5)$ it gives the same $48$ cones and the same $80$ rays outside $\E\cup\RR$. Its order of branching gives two additional rays, both contained in cones of dimension two already found, so that the two unions of terminal cones agree.
\end{proof}

The bound $14$ concerns primitive pairs only. We cannot hope, more generally, for finitely many TCPs of a given weight~\cite{CGGK2006}. Let $P=1+\varepsilon x^h-x^{2h}$ and $Q=\eta x^t(1+x^{2h})$, where $\varepsilon,\eta\in\{1,-1\}$ and $h\ge1$ and $t$ are integers with $t\notin\{-2h,-h,0,h,2h\}$. Then $P;Q$ is a disjoint TCP of weight $5$, and $P+Q;P-Q$ is a conjoint TCP of weight $10$ by Lemma~\ref{lem:conjoint}. For $h=1$ and $t>2$ it cannot be contracted, and its length is $t+3$. So nonprimitive pairs of weight $10$ occur at every length $n\ge6$, and it is Lemma~\ref{lem:supportproduct} which separates them from the eight primitive ones.

\section{Weight thirteen}\label{sec:thirteen}

Since $p^2+q^2=13$, the sums of the two sequences have absolute values $2$ and $3$. By Lemma~\ref{lem:span} the possible weight distributions are $(2,11)$, $(3,10)$, $(4,9)$, $(5,8)$ and $(6,7)$. As $13$ is prime, every contracted pair is primitive. Lemma~\ref{lem:twoterm}(iii) excludes $(2,11)$. For $(3,10)$ the three nonzero entries of the shorter sequence have the same sign, so Corollary~\ref{cor:threeterm} applies, and a little more can be said.

\begin{remark}\label{rem:310}
Let $A;B$ be a reduced TCP with weight distribution $(3,10)$. The sum of $A$ is odd, and since $12$ is not a square it is $\pm3$. Negating $A$ if necessary, we have $A=1+x^a+x^N$ and $B(1)^2=4$. At $x=-1$ the value $A(-1)=1+(-1)^a+(-1)^N$ is $3$, $1$ or $-1$, and for the same reason it must be $3$, so that $a$ and $N$ are even. At $x=i$ the three terms of $A$ are then real, and since $12$ is not a sum of two squares we find in the same way that $A(i)=3$, that is, $4$ divides $a$ and $N$. So in a contracted pair of this kind $B$ would have a nonzero entry in a position not divisible by four. The enumeration below shows that there is no such pair.
\end{remark}

\begin{theorem}\label{thm:13}
Up to equivalence there are exactly seven primitive TCPs of weight $13$, and they are given in Table~\ref{tab:13}. There are none with weight distribution $(2,11)$, $(3,10)$ or $(5,8)$. The distribution $(4,9)$ gives two pairs, of lengths $11$ and $17$, and $(6,7)$ gives five, of lengths $9,14,15,19,19$. Every cone $\cC_\pi$ at weight $13$ is a ray.
\end{theorem}

\begin{table}[htbp]
\centering\small
\begin{tabular}{@{}rcll@{}}\toprule
$n$ & $(r,s)$ & $A$ & $B$\\\midrule
9 & $(6,7)$ & \texttt{10-1-0011} & \texttt{100---1--}\\
11 & $(4,9)$ & \texttt{1000-000101} & \texttt{1110-110-1-}\\
14 & $(7,6)$ & \texttt{100-0-10010011} & \texttt{110-100001000-}\\
15 & $(7,6)$ & \texttt{101-00010-01001} & \texttt{10100--00-0000-}\\
17 & $(9,4)$ & \texttt{1001010-110-0-001} & \texttt{1000000010100000-}\\
19 & $(7,6)$ & \texttt{1000-00000101010-01} & \texttt{110000100000-00001-}\\
19 & $(7,6)$ & \texttt{10100000-0001010-01} & \texttt{100000110001-00000-}\\
\bottomrule
\end{tabular}
\caption{The primitive TCPs of weight $13$, from \cite[Table~3]{CGGK2006}.}\label{tab:13}
\end{table}

\begin{proof}
For each weight distribution there are eleven gaps, and the initial cone has dimension ten. Taking the first entries to be $1$, and requiring last entries of opposite signs and $p^2+q^2=13$, leaves $168$, $112$, $168$, $142$ and $158$ pairs of sign words for the five weight distributions, $748$ in all. The first program reduces them by independent reversals. For a sign word $\alpha$ of length $r$ which starts with $1$, reversing and negating if necessary gives the word $\alpha'$ with $\alpha'_i=\alpha_r\alpha_{r+1-i}$, and the list of gaps is reversed. The program retains the lexicographically least of the four pairs of words obtained in this way, which leaves $84$, $56$, $44$, $43$ and $53$ cases. Since the search covers all positive gaps for every retained pair, no solution is lost. Alternating is applied only after the supports are known, because its effect on the signs depends on the parities of the positions.

After this reduction the program visits $10\,068\,875$ cones and considers $385\,211\,496$ sections. It gives $14$ rays, which become $40$ rays when the reversals are restored. The second program uses all $748$ pairs of sign words and visits $23\,380\,781$ cones. It gives precisely the same $40$ rays. Neither program finds a terminal cone for $(2,11)$, $(3,10)$ or $(5,8)$. The distribution $(2,11)$ was included as a check.

By Lemma~\ref{lem:transfer} every TCP of weight $13$ is an expansion of a pair on one of these rays. Reduction by equivalence gives the seven pairs of Table~\ref{tab:13}. In particular, the two pairs of length $19$ are inequivalent.
\end{proof}

Theorems~\ref{thm:ten} and~\ref{thm:13}, together with the results recalled in the Introduction, prove Conjecture~\ref{conj:finite} for every weight below $16$.

\section{Weights sixteen and seventeen}\label{sec:nextweights}

\subsection{Weight sixteen}\label{sec:weight16}

At weight $16$ the sums of the two sequences are $\pm4$ and $0$, so both sequences have even weight, and the weight distributions are $(2,14)$, $(4,12)$, $(6,10)$ and $(8,8)$. Lemma~\ref{lem:twoterm}(iv) excludes $(2,14)$ at every length. For those signs of $(4,12)$ in which the sequence of weight four has sum $\pm4$, Corollary~\ref{cor:threeterm} already forces every cone $\cC_\pi$ to be a ray. Lemma~\ref{lem:supportproduct} identifies the decomposable pairs.

\begin{theorem}\label{thm:complete16}
Up to equivalence there are exactly fifteen primitive TCPs of weight $16$, and they are given in Table~\ref{tab:complete16}. Their lengths are
\[
 12,13,13,14,15,16,16,17,17,17,21,23,23,23,29.
\]
Twelve have weight distribution $(8,8)$, one has $(4,12)$ and two have $(6,10)$. Every cone $\cC_\pi$ at weight $16$ has dimension at most three, and every cone of dimension at least two is contained in $\E$ or in $\RR$. Consequently every contracted TCP of weight $16$ is either equivalent to one of the fifteen or decomposable, and then of the form described in Lemma~\ref{lem:supportproduct}.
\end{theorem}

\begin{proof}
Taking the first entries to be $1$, requiring last entries of opposite signs and the admissible sums, and reducing by independent reversals as in the proof of Theorem~\ref{thm:13}, leaves $532$, $330$ and $388$ cases for the weight distributions $(4,12)$, $(6,10)$ and $(8,8)$, $1250$ in all. At $(8,8)$ both assignments of the sums $\pm4$ and $0$ to the two sequences are retained. There are fourteen gaps, and the initial cone has dimension thirteen.

Our first program implements the search of Section~\ref{sec:enum}. At each stage the positive and the negative residuals, counted with their multiplicities, must admit a perfect matching in which matched groups can take equal values. We discard a cone if there is no such matching, and we equate only those pairs of groups which occur in some perfect matching. No solution is lost in this way, since every solution determines such a matching. Repeated cones are identified by their complete lists of generators, and the intermediate calculations use $128$-bit integers.

This program gave $517$ terminal cones of dimension one, $465$ of dimension two and $57$ of dimension three, counting repetitions. These are $256$, $219$ and $24$ distinct cones, respectively. We checked all its outputs with two further programs. The checks include the rank over $\Q$ and the cancellation of the differences on each cone, and a point with positive integer coordinates was obtained on each cone. The generators of each cone of dimension greater than one satisfy either the equations of $\E$ or those of $\RR$ throughout. The $256$ rays fall into $88$ equivalence classes, of which $73$ lie in $\E\cup\RR$.

A second program enumerated all $1250$ cases from their initial cones. The lists of terminal cones differed in $21$ cases, all of weight distribution $(8,8)$. In each case the two unions were equal, as verified by exact containment tests in both directions (Section~S3 of the supplementary material).

By Lemma~\ref{lem:transfer} every cone $\cC_\pi$ has dimension at most three, and those of dimension at least two are contained in $\E$ or in $\RR$. Lemma~\ref{lem:supportproduct} now gives $88-73=15$ primitive pairs, as in the proof of Theorem~\ref{thm:ten}. As a check we formed all $64$ images of each of the $256$ pairs under interchanging, reversing, negating and alternating, using the sequences themselves, and evaluated their autocorrelation coefficients directly. This gave the same classes. The last assertion follows from Lemma~\ref{lem:supportproduct}.
\end{proof}

The pair of length $29$ in Table~\ref{tab:complete16} is not in the tables of~\cite{CGGK2006,CGK2007}, which together account for the other fourteen pairs. A primitive pair of weight $16$ has length at most $29$, but nonprimitive pairs occur at every length $n\ge8$. Indeed, take the Golay sequences \texttt{(111-);(11-1)} of length four, shift one of them by $n-4$ places and apply Lemma~\ref{lem:conjoint}.

\begin{table}[htbp]
\centering\small
\setlength{\tabcolsep}{5pt}
\begin{tabular}{@{}rrcll@{}}\toprule
No. & $n$ & $(r,s)$ & $A$ & $B$\\\midrule
1 & 12 & $(8,8)$ & \texttt{1-0-100--0--} & \texttt{10-11-0--001}\\
2 & 13 & $(8,8)$ & \texttt{1--1101000-0-} & \texttt{1-0-111001001}\\
3 & 13 & $(8,8)$ & \texttt{1-1000110-0--} & \texttt{10-1010-01101}\\
4 & 14 & $(8,8)$ & \texttt{1-1-00--0000--} & \texttt{10-010--0-0101}\\
5 & 15 & $(8,8)$ & \texttt{1-110100000110-} & \texttt{1-001---0001001}\\
6 & 16 & $(8,8)$ & \texttt{1--100000-0-0-0-} & \texttt{1-01000010---001}\\
7 & 16 & $(8,8)$ & \texttt{1-10-0-00000-011} & \texttt{100-0-0--010-00-}\\
8 & 17 & $(12,4)$ & \texttt{1--1-10100---00--} & \texttt{10-00000000000-01}\\
9 & 17 & $(8,8)$ & \texttt{1--100000---0000-} & \texttt{1-0010100-00-0-01}\\
10 & 17 & $(10,6)$ & \texttt{1-10110011000--01} & \texttt{1-01000-00000100-}\\
11 & 21 & $(8,8)$ & \texttt{1-00000-1000--00000--} & \texttt{10-010001000-0-0-0001}\\
12 & 23 & $(8,8)$ & \texttt{1-010000000000000---101} & \texttt{1-000000-0100000--00-0-}\\
13 & 23 & $(8,8)$ & \texttt{1-00000-100000110000011} & \texttt{10-000-010101000-00000-}\\
14 & 23 & $(6,10)$ & \texttt{1010-000000-000-0000001} & \texttt{10100010010--101001000-}\\
15 & 29 & $(8,8)$ & \texttt{10-0-000000000-000-0100000101} & \texttt{100--00-0000000000000-001-00-}\\
\bottomrule
\end{tabular}
\caption{The primitive TCPs of weight $16$. Pair $15$ does not appear in the tables of \cite{CGGK2006,CGK2007}.}\label{tab:complete16}
\end{table}

\subsection{Weight seventeen}\label{sec:weight17}

At weight $17$ the sums of the two sequences have absolute values $1$ and $4$. A sequence of weight two has neither sum, so by Lemma~\ref{lem:span} the possible weight distributions are $(3,14)$, $(4,13)$, $(5,12)$, $(6,11)$, $(7,10)$ and $(8,9)$. For $(3,14)$ and $(4,13)$ Corollaries~\ref{cor:threeterm} and~\ref{cor:bound} show that a contracted pair has length at most $8193$.

For $(3,14)$ we made an additional computation~\cite{Archive}. Write $A=1+\varepsilon x^a+\delta x^N$, where $0<a<N$ and $13\le N\le8192$. Evaluating~\eqref{eq:norm} at $1$, $-1$ and $i$ we find that $|A(1)|=|A(-1)|=1$ and $|A(i)|^2\ne5$, since $8$ is not a square and $12$ is not a sum of two squares. This leaves $50\,321\,315$ choices. For each odd prime $\ell\le997$, $\ell\ne17$, we exclude $A$ if $17-AA^*$ has a simple root of norm one in $\F_{\ell^2}\setminus\F_\ell$. Indeed, the minimal polynomial of such a root over $\F_\ell$ is equal to its own reverse, so it divides $B$ and the reverse $B^R$ of $B$ to the same power, and it cannot have odd multiplicity in $x^N(17-AA^*)=BB^R$. The $4090$ remaining choices have $a=2d$, $N=4d$, $4\le d\le2048$, $\varepsilon=\pm1$ and $\delta=-1$, and Remark~\ref{rem:twoterm-reduction} excludes this family. All six weight distributions were nevertheless retained in the enumeration.

\begin{theorem}\label{thm:complete17}
Up to equivalence there are exactly twelve primitive TCPs of weight $17$, and they are given in Table~\ref{tab:complete17}. Their lengths are
\[
13,14,14,14,14,15,15,15,21,22,31,33.
\]
Four of them have weight distribution $(7,10)$ and eight have $(8,9)$. Every cone $\cC_\pi$ at weight $17$ is a ray.
\end{theorem}

\begin{proof}
We take both first entries to be $1$, and the last entries have opposite signs. Reduction by independent reversals gives $1001$, $462$, $765$, $362$, $572$ and $536$ cases for the six weight distributions in the order given above. A separate enumeration of the signs gave the same $3698$ cases.

For each case we use the search of Section~\ref{sec:enum} with the condition on perfect matchings used at weight $16$, and we identify repeated cones by their full lists of generators. No restriction is imposed on the dimension or on the length. When a case is divided into smaller searches, each starting cone is reconstructed from the equations along the corresponding branch, and the results of all these searches are required before the case is counted as complete.

There are no terminal cones for $(3,14)$, $(4,13)$, $(5,12)$ or $(6,11)$. The distributions $(7,10)$ and $(8,9)$ give $8$ and $16$ rays, respectively, and no cones of higher dimension. By Lemmas~\ref{lem:coverage} and~\ref{lem:transfer} every cone $\cC_\pi$ is one of these rays. Contraction and reduction by equivalence give the twelve pairs of Table~\ref{tab:complete17}, and we checked their autocorrelation coefficients directly. They are primitive because $17$ is prime.
\end{proof}

We used one enumeration for the six weight distributions and checked its outputs in $101$ batches. The archive~\cite{Archive} contains the original cases, the results for the subdivided cases and the programs for reading them, and the supplementary material describes the checks. Reading the outputs and repeating the search from the initial cones are separate computations.

\begin{table}[htbp]
\centering\small
\setlength{\tabcolsep}{5pt}
\begin{tabular}{@{}rrcll@{}}\toprule
No. & $n$ & $(r,s)$ & $A$ & $B$\\\midrule
1 & 13 & $(9,8)$ & \texttt{1-110-0110-0-} & \texttt{1-10-00011101}\\
2 & 14 & $(10,7)$ & \texttt{1-1-010-011011} & \texttt{100100---1000-}\\
3 & 14 & $(8,9)$ & \texttt{1-0-00--00-01-} & \texttt{1-00---01100-1}\\
4 & 14 & $(9,8)$ & \texttt{1-10---0110001} & \texttt{1-01--000-0-0-}\\
5 & 14 & $(8,9)$ & \texttt{1-101000-01011} & \texttt{1001-011---00-}\\
6 & 15 & $(10,7)$ & \texttt{10--1-011100101} & \texttt{100-0011-10000-}\\
7 & 15 & $(8,9)$ & \texttt{1-110-000001101} & \texttt{1-1100-0010--0-}\\
8 & 15 & $(8,9)$ & \texttt{101-110-0001001} & \texttt{101-010110--00-}\\
9 & 21 & $(10,7)$ & \texttt{100-1011000-00-110001} & \texttt{100-10010000000--000-}\\
10 & 22 & $(8,9)$ & \texttt{101-0--000--000000000-} & \texttt{101000-01-010-0000-001}\\
11 & 31 & $(8,9)$ & \texttt{1-0000000000--000-10000000000--} & \texttt{10-000-00010-0-0000000101000001}\\
12 & 33 & $(7,10)$ & \texttt{100-000000010000-0000-00000001001} & \texttt{100000-010-0-00000-0-0-010000000-}\\
\bottomrule
\end{tabular}
\caption{The primitive TCPs of weight $17$. Pairs $11$ and $12$ do not appear in the tables of \cite{CGGK2006,CGK2007}.}\label{tab:complete17}
\end{table}

Ten of the twelve pairs are in the tables of~\cite{CGGK2006,CGK2007}, where the largest length is $22$. It was asked in~\cite{CGGK2006} whether the large gaps in the lengths of primitive $\TCP(*,16)$'s and $\TCP(*,17)$'s are anomalous. The pairs of lengths $31$ and $33$ show how large such a gap can be, and since they are easily verified by hand we do so here.

\begin{proposition}\label{prop:long17}
The polynomials
\begin{align*}
A&=(1-x)(1-x^{17})-x^{12}(1+x)(1+x^{17})=1-x-x^{12}-x^{13}-x^{17}+x^{18}-x^{29}-x^{30},\\
B&=1-x^2-x^6+x^{10}-x^{12}-x^{14}+x^{22}+x^{24}+x^{30}
\end{align*}
form a primitive $\TCP(31,17)$, and the polynomials
\begin{align*}
A'&=1-x^3+x^{11}-x^{16}-x^{21}+x^{29}+x^{32},\\
B'&=1-x^6+x^8-x^{10}-x^{12}-x^{18}-x^{20}-x^{22}+x^{24}-x^{32}
\end{align*}
form a primitive $\TCP(33,17)$.
\end{proposition}

\begin{proof}
Writing $S_j=x^j+x^{-j}$, direct multiplication gives
\begin{align*}
AA^*&=8+S_4-S_6+2S_{16}+2S_{18}+S_{28}-S_{30},\\
BB^*&=9-S_4+S_6-2S_{16}-2S_{18}-S_{28}+S_{30},\\
A'A'^*&=7-2S_8-S_{10}-2S_{16}+2S_{18}-S_{26}+S_{32},\\
B'B'^*&=10+2S_8+S_{10}+2S_{16}-2S_{18}+S_{26}-S_{32}.
\end{align*}
In both cases the sum is $17$. The first pair has nonzero entries in positions $0$ and $1$, and the second in positions $3$ and $11$, so neither can be contracted, and both are primitive because $17$ is prime.
\end{proof}

These are pairs $11$ and $12$ of Table~\ref{tab:complete17}, and Theorem~\ref{thm:complete17} shows that there are no others of length greater than $22$.

\section{Weight twenty}\label{sec:twenty}

There are two questions concerning weight $20$. Do the known pairs exhaust the lengths already considered in~\cite{CGGK2006,CGK2007}? Is there a primitive pair of greater length? We determine all the primitive pairs by the method of Section~\ref{sec:enum} and then compare them with the earlier tables.

At weight $20$ the equation $p^2+q^2=20$ gives sums of absolute values $2$ and $4$, in either order, so both sequences have even weight. By Lemma~\ref{lem:span} the possible weight distributions are $(2,18)$, $(4,16)$, $(6,14)$, $(8,12)$ and $(10,10)$.

\begin{proposition}\label{prop:twoterm20}
There is no TCP with weight distribution $(2,18)$.
\end{proposition}

\begin{proof}
The sequence of weight two has sum $\pm2$, so after reducing and negating it is $1+x^N$, and the other sequence satisfies $BB^*=18-x^N-x^{-N}$. We apply Lemma~\ref{lem:twoterm}(i) with $s=18$ and $\varepsilon=1$. Here $K=\Q(\sqrt5)$, and with $\theta=(1+\sqrt5)/2$ we have $\alpha=9+4\sqrt5=\theta^6$. So $N=2M$, and $B=\pm F\bar F$ for a monic factor $F$ of $x^{2M}-\theta^6$ of degree $M$.

Suppose that $3$ does not divide $M$. Both factors in $x^{2M}-\theta^6=(x^M-\theta^3)(x^M+\theta^3)$ are irreducible over $K$ by Capelli's criterion. Indeed, a $p$th root of $\pm\theta^3$ in $K$ would be a unit $\pm\theta^j$ with $jp=3$, which is impossible for a prime $p$ dividing $M$, and $\pm\theta^3$ is not in $-4K^4$ because it is positive in one of the real embeddings of $K$. Hence $F=x^M\pm\theta^3$. Since $\theta^3\bar\theta^3=-1$ and $\theta^3+\bar\theta^3=4$, the coefficient of $x^M$ in $B$ is $\pm4$.

Suppose that $M=3k$. With $t=x^k$ we have
\[
x^{6k}-\theta^6=(t-\theta)(t+\theta)(t^2+\theta t+\theta^2)(t^2-\theta t+\theta^2).
\]
The first two factors are irreducible over $K$ as polynomials in $x$, as in the proof of Lemma~\ref{lem:twoterm}. If $\rho$ is a root of $y^2\pm\theta y+\theta^2$, then $K(\rho)=K'=K(\sqrt{-3})$, and the norm of $\rho$ from $K'$ to $K$ is $\theta^2$. If $\rho=\tau^p$ with $\tau\in K'$ and $p$ prime, then the norm of $\tau$ is a unit of $K$ which is positive in both real embeddings. Such units are the even powers $\theta^{2j}$, and taking norms gives $jp=1$, a contradiction. If $\rho=-4\eta^4$ with $\eta\in K'$, then the norm $\nu$ of $\eta$ satisfies $16\nu^4=\theta^2$, so that $\nu^2=\pm\theta/4$. Neither of these is a square in $K$, since each is negative in one real embedding. Capelli's criterion now shows that $x^k-\rho$ is irreducible over $K'$, and so the last two factors are irreducible over $K$ as polynomials in $x$, of degree $2k$.

A factor $F$ of degree $3k$ therefore consists of one factor of degree $k$ and one of degree $2k$. The four possibilities for $F\bar F$ are
\[
t^6\pm4t^3-1,\qquad
t^6\pm2t^5+2t^4-2t^2\pm2t-1,
\]
where the two signs in the second expression agree. Each has a coefficient of absolute value greater than one, so $B$ is not ternary.
\end{proof}

By Lemma~\ref{lem:supportproduct} a TCP of weight $20$ is decomposable precisely when it has weight distribution $(10,10)$ and is conjoint, possibly after one of its sequences is reversed. It then arises from $(1);(1)$ and a disjoint TCP of weight $10$.

\begin{theorem}\label{thm:complete20}
Up to equivalence there are exactly $81$ primitive TCPs of weight $20$, and they are given in Tables~\ref{tab:classes20} and~\ref{tab:balanced20}. The weight distributions $(6,14)$, $(8,12)$ and $(10,10)$ contribute $3$, $27$ and $51$ pairs, respectively. The maximum length is $33$, and it is attained by a single pair.
\end{theorem}

\begin{proof}
Proposition~\ref{prop:twoterm20} disposes of $(2,18)$. For each remaining weight distribution we take both first entries to be $1$. The two last entries have opposite signs, and we retain the sign words whose sums have absolute values $2$ and $4$, in either order. Reversing either word and negating it if necessary preserves these conditions. For $(10,10)$, interchanging the two sequences acts without fixed points on the $6608$ classes under reversal, since the two words have sums of different absolute values. This leaves $3304$ cases. Table~\ref{tab:counts20} gives the counts at each stage.

There are $18$ gaps, and the initial cone has dimension $17$. At this weight we use a flow to decide which equalities need to be considered. Join a group of positive residual to a group of negative residual if the difference of their two values takes both signs at the generators. For distinct groups this is precisely the condition that the two values can be equal at a point with positive gaps. Each positive group supplies as many units as its residual, and a negative group requires as many units as the absolute value of its residual. We give each arc a capacity equal to the smaller of the two amounts at its ends. At a solution we can match units of opposite sign at each value, and this gives an integral flow which meets every supply and demand. If there is no such flow, we discard the cone.

We call an arc admissible if it carries a positive flow in some integral flow which meets every supply and demand. Fix one such flow. An arc which it uses is admissible, and an unused arc is admissible if and only if it belongs to a directed cycle in the residual graph on the groups. Indeed, the difference of two flows which meet all demands is a circulation, and conversely, adding one unit round a residual cycle preserves the totals at every group. We choose a group with the fewest admissible partners, and for each such partner we equate the two values and proceed as in Section~\ref{sec:enum}. Every solution belongs to at least one of the sections, so Lemma~\ref{lem:coverage} applies. Repeated cones within a case are identified by comparing the complete ordered lists of their generators.

The $23\,950$ cases give $42\,159$ terminal cones, counting repetitions, and all of them have dimension at most three. For each distinct cone of dimension greater than one we determined the extreme rays anew by intersecting its span with the nonnegative orthant, and we grouped together the differences which agree at all the generators. The sum of the signs in each group was zero. Hence the differences cancel throughout the cone, including points where further differences coincide.

Only the weight distribution $(10,10)$ gives cones of dimension greater than one. We obtained $1779$ distinct cones of dimension two and $175$ of dimension three. Of these $1954$ cones, $728$ are contained in $\E$ alone, $808$ in $\RR$ alone and $418$ in both. In making each test we required the same equations to hold at \emph{all} generators of the cone. By Lemma~\ref{lem:supportproduct} these cones contain only decomposable pairs.

It remains to consider the rays. For $(6,14)$ and $(8,12)$ the $561$ terminal cones of dimension one are $59$ distinct rays, and they all give primitive pairs. For $(10,10)$ the $21\,493$ terminal cones of dimension one are $1903$ distinct rays. Of these, $1801$ lie in $\E\cup\RR$, and the remaining $102$ give primitive pairs. On each ray the integer vector of gaps with coprime coordinates gives the unique contracted pair with the prescribed signs, and we checked~\eqref{eq:norm} directly for it.

We reduced the resulting $161$ pairs by interchanging, reversing, negating and alternating, which give at most $64$ images of each. The $81$ pairs so obtained have distinct pairs of supports, even after independent reversal and interchanging, so they are inequivalent.

By Lemmas~\ref{lem:coverage} and~\ref{lem:transfer} every solution lies in a terminal cone and every cone $\cC_\pi$ is contained in the span of a terminal cone. The terminal cones of dimension greater than one contribute only decomposable pairs. The list of primitive pairs is therefore complete at every length. Table~\ref{tab:length20} gives their lengths, with just one pair of length $33$.
\end{proof}

\begin{table}[htbp]
\centering\small
\setlength{\tabcolsep}{4.7pt}
\begin{tabular}{@{}lrrrrrrrr@{}}\toprule
 & \multicolumn{3}{c}{Pairs of sign words} & \multicolumn{3}{c}{Terminal cones} & \multicolumn{2}{c}{Primitive}\\
\cmidrule(lr){2-4}\cmidrule(lr){5-7}\cmidrule(l){8-9}
$(r,s)$ & All & Reversal & Cases & $d=1$ & $d=2$ & $d=3$ & Rays & Pairs\\\midrule
$(4,16)$  & 22\,022 & 7035 & 7035 & 0 & 0 & 0 & 0 & 0\\
$(6,14)$  & 24\,200 & 6810 & 6810 & 15 & 0 & 0 & 4 & 3\\
$(8,12)$  & 25\,074 & 6801 & 6801 & 546 & 0 & 0 & 55 & 27\\
$(10,10)$ & 25\,312 & 6608 & 3304 & 21\,493 & 17\,953 & 2152 & 102 & 51\\\midrule
Total & 96\,608 & 27\,254 & 23\,950 & 22\,054 & 17\,953 & 2152 & 161 & 81\\\bottomrule
\end{tabular}
\caption{Weight $20$. The pairs of sign words satisfy the conditions on the first and last entries and on the sums. The second column counts them up to independent reversals, and the cases also take account of interchanging for $(10,10)$. Terminal cones of dimension $d$ are counted with repetitions. The last two columns count the distinct rays which give primitive pairs, and the inequivalent primitive pairs.}\label{tab:counts20}
\end{table}

\begin{table}[htbp]
\centering\small
\setlength{\tabcolsep}{4pt}
\begin{tabular}{@{}l*{17}{r}@{}}\toprule
$n$ & 14 & 15 & 16 & 17 & 18 & 19 & 20 & 21 & 22 & 23 & 24 & 25 & 26 & 28 & 30 & 33 & Total\\\midrule
$(6,14)$ & 0 & 0 & 0 & 1 & 0 & 1 & 1 & 0 & 0 & 0 & 0 & 0 & 0 & 0 & 0 & 0 & 3\\
$(8,12)$ & 1 & 4 & 3 & 3 & 1 & 3 & 4 & 3 & 0 & 0 & 2 & 0 & 2 & 0 & 1 & 0 & 27\\
$(10,10)$ & 1 & 3 & 6 & 5 & 5 & 6 & 4 & 2 & 6 & 7 & 0 & 4 & 0 & 1 & 0 & 1 & 51\\\midrule
All & 2 & 7 & 9 & 9 & 6 & 10 & 9 & 5 & 6 & 7 & 2 & 4 & 2 & 1 & 1 & 1 & 81\\\bottomrule
\end{tabular}
\caption{The numbers of inequivalent primitive pairs of weight $20$ and length $n$. There are none of any other length.}\label{tab:length20}
\end{table}

Theorem~\ref{thm:complete20} completes the proof of Theorem~\ref{thm:main}. The only weights between $17$ and $20$, namely $18$ and $19$, are not admissible.

\subsection{An exhaustive search by length}

The supplementary material describes the checks on all $23\,950$ cases, including those with no terminal cone, and the records of the cases and the programs are in~\cite{Archive}. For an independent check on the pairs themselves we used the following method, which divides naturally into two parts as in~\cite{Craigen2003}: first, decide where to place the zeros; then, determine the sign of all nonzero entries.

Fix $n$, $10\le n\le33$. Both supports contain $0$ and $n-1$. For each weight distribution we take the supports up to independent reversal and leave out those which can be contracted, and for $(10,10)$ we leave out the pairs of supports which are equal or become equal when one of them is reversed, which excludes the decomposable pairs by Lemma~\ref{lem:supportproduct}. For $k>0$ let $c_k$ be the number of pairs of positions at distance $k$ in the same sequence. Exactly $c_k/2$ of these pairs must have entries of opposite signs, so $c_k$ is even; that is, the two supports form a Boolean complementary pair in the sense of~\cite{Craigen2003}. Writing the sign in position $i$ of a sequence as $(-1)^{z_i}$, we obtain
\[
  \sum(z_i+z_j)\equiv c_k/2\pmod 2,\qquad 1\le k<n,
\]
where the sum is over these $c_k$ pairs of positions. With both first entries fixed at $1$, there remain eighteen binary unknowns. We solve the equations over $\F_2$ and evaluate the autocorrelation coefficients of each solution over the integers. The $1\,158\,494$ pairs of supports which pass the above tests gave $301\,276$ solutions over $\F_2$. Of these, $164$ are TCPs, and they give precisely the $81$ pairs of Theorem~\ref{thm:complete20}. This search verifies the list up to length $33$ (Section~S7 of the supplementary material). A second enumeration by supports and signs, described in Section~S5, extends the check to length $35$ and finds no further primitive pairs. The cone enumeration proves that $33$ is the maximum length of a primitive pair of weight $20$.

For a direct check of the maximum length, take pair~$81$ in Table~\ref{tab:balanced20}. The autocorrelation coefficients $N_A(k)$ and $N_B(k)$, $k>0$, vanish except for $k=8,12,20,22,24,26,32$. For these $k$ the values of $N_A(k)$ are $1,-1,-2,1,-2,-1,1$, and the values of $N_B(k)$ are their negatives. The sequence $A$ has nonzero entries in positions $3$ and $5$, so the pair cannot be contracted, and the pair is not conjoint, nor does it become so when one sequence is reversed.

\subsection{Comparison with earlier results}\label{sec:compare20}

Gysin and Seberry~\cite[Table~5 and Appendix~A]{GS2001} give existence results for TCPs of given length and weight. For example, their entry for length $20$ and weight $20$ uses the construction from a pair of weight $10$. In a comparison of primitive pairs we need the two sequences themselves, since several inequivalent pairs may have the same length and weight. Nor does the existence of a weighing matrix constructed from two circulants imply that the two sequences have zero NPAF.

We compared each of the $81$ pairs with the pairs of weight $20$ in Table~3 of~\cite{CGGK2006} and in Table~2 of~\cite{CGK2007}. The change in the definition of the product cannot affect this comparison, because the least weight affected by that change is $25$~\cite[p.~959]{CGK2007}. We evaluated the autocorrelation coefficients of the pairs in the two tables and reduced them by the operations of Theorem~\ref{thm:equiv}. Independently we compared the supports, allowing either support to be reversed and the two to be interchanged. The two comparisons agree.

The two tables contain $51$ and $65$ pairs of weight $20$, respectively. In each table the $38$th and the $39$th of these pairs are equivalent by reversal of the first sequence. In the electronic text of Table~2 of~\cite[p.~962]{CGK2007}, the $62$nd entry of this weight has $N_A(10)+N_B(10)=4$ and $N_A(11)+N_B(11)=-4$, and we omit it. Its length is $23$, and the other pairs of this length in that table already give all seven pairs of length $23$ obtained here. Thus the two tables contain $50$ and $63$ inequivalent pairs, respectively, and every pair in the former occurs in the latter. Table~\ref{tab:history20} gives the comparison by weight distribution.

\begin{table}[htbp]
\centering\small
\begin{tabular}{@{}lr*{2}{w{c}{4.8em}}rrr@{}}\toprule
& & \multicolumn{2}{c}{Pairs which appear in} & \multicolumn{3}{c}{Pairs which do not appear}\\
\cmidrule(lr){3-4}\cmidrule(l){5-7}
$(r,s)$ & Pairs & \cite{CGGK2006} & \cite{CGK2007} & $n=20$ & $n>23$ & Total\\\midrule
$(6,14)$  & 3  & 3  & 3  & 0 & 0 & 0\\
$(8,12)$  & 27 & 18 & 18 & 4 & 5 & 9\\
$(10,10)$ & 51 & 29 & 42 & 3 & 6 & 9\\\midrule
All & 81 & 50 & 63 & 7 & 11 & 18\\\bottomrule
\end{tabular}
\caption{The primitive pairs of weight $20$ and the tables of~\cite{CGGK2006,CGK2007}. The last three columns count the pairs which appear in neither table.}\label{tab:history20}
\end{table}

Complete results were reported up to length $21$ in~\cite{CGGK2006}, and exhaustive searches up to length $23$ in~\cite[p.~963, item~4]{CGK2007}. At length $20$ both tables give two pairs, which are our pairs $18$ and $60$, whereas we obtain nine. Of the seven additional pairs, four have weight distribution $(8,12)$ and three have $(10,10)$. They are pairs $19$--$22$ and $57$--$59$.

Since these pairs lie within the range of the earlier searches, we give one of them in detail. For pair~$19$ the nonzero autocorrelation coefficients are
\[
\begin{array}{c|rrrrrrr}
 k&1&4&11&12&15&18&19\\ \hline
 N_A(k)&-1&-2&3&-1&-1&1&-1\\
 N_B(k)& 1& 2&-3&1&1&-1&1
\end{array}.
\]
The sequence $A$ has nonzero entries in positions $0$ and $1$, so the pair cannot be contracted, and the weights of its two sequences are different, so it is primitive by Lemma~\ref{lem:supportproduct}. A separate exhaustive search by sums and autocorrelation coefficients gives the same nine pairs at length $20$ and the same $70$ pairs up to length $23$.

The eleven pairs $26$--$30$ and $76$--$81$ have lengths
\[
             24,\ 24,\ 25,\ 25,\ 25,\ 25,\ 26,\ 26,\ 28,\ 30,\ 33,
\]
which are beyond the range of the exhaustive searches of~\cite{CGGK2006,CGK2007}. We found none of the eighteen additional pairs in the literature which we examined, and they are marked by an asterisk in Tables~\ref{tab:classes20} and~\ref{tab:balanced20}. The supplementary material gives the details of the comparison and the sources consulted.

The question whether inequivalent primitive pairs can have the same supports was raised in~\cite[Section~4.5]{CGGK2006}. With the revised definition of primitivity, Craigen, Gibson and Koukouvinos~\cite[p.~963, item~7]{CGK2007} proposed the conjecture that this cannot happen. The following corollary confirms their conjecture for the five weights considered here. It therefore holds for every weight up to $20$, since at each of the remaining admissible weights $1$, $2$, $4$, $5$ and $8$ there is at most one equivalence class of primitive pairs.

\begin{corollary}\label{cor:support20}
Let $w\in\{10,13,16,17,20\}$. Two primitive TCPs of weight $w$ with the same supports are equivalent. Moreover, every reduced TCP which has the same supports as a primitive TCP of weight $w$ is primitive, and so is equivalent to it.
\end{corollary}

\begin{proof}
Let $S$ be the support of a sequence of a reduced pair of length $N+1$. Replace $S$ by the smaller, in lexicographic order, of $S$ and $N-S$. Do this for both sequences and arrange the two sets so obtained in lexicographic order. The result is not changed by interchanging, reversing, negating or alternating the pair. Each of the $123$ pairs of Theorem~\ref{thm:main} gives a different result, so by Theorem~\ref{thm:main} two primitive pairs with the same supports are equivalent. A TCP which has the same supports as a primitive pair cannot be contracted. At weights $13$ and $17$ it is primitive because the weight is prime. At the other three weights it is primitive because, by Lemma~\ref{lem:supportproduct}, the supports alone decide whether a pair is decomposable.
\end{proof}

As a separate check we fixed the two first entries at $1$ and determined all TCPs on each of the $123$ pairs of supports. There are four of them for pairs $1,3,4,7$ of Table~\ref{tab:complete16}, pair $3$ of Table~\ref{tab:complete17} and pair $48$ of Table~\ref{tab:balanced20}, and two for each of the other $117$ pairs of supports. In every case they are all equivalent.

\section{A question on complementary arrays}\label{sec:question}

If one array has four nonzero entries, Theorem~\ref{thm:threeterm} bounds the rank by two, and the Golay array pair of Remark~\ref{rem:sharp} shows that equality is possible. At weights $16$ and $20$ a further restriction follows from our results. By Corollary~\ref{cor:arrays} every ternary complementary array pair of rank at least two and weight $16$ or $20$ is a product. The argument of Lemma~\ref{lem:supportproduct} applies also on a lattice, since a factor of weight four has two terms in each array and the two differences agree up to sign. Thus the two supports coincide after multiplication by a monomial and, if necessary, inversion of the variables in one array.

Can this last assertion be proved directly from $AA^*+BB^*=w$ for $w=16$ and $w=20$? Lemma~\ref{lem:conjoint} would then give finiteness at these two weights independently of the enumeration.

\begin{table}[tbp]
\centering\small
\renewcommand{\arraystretch}{0.92}
\setlength{\tabcolsep}{5pt}
\begin{tabular}{@{}rrcll@{}}\toprule
No. & $n$ & $(r,s)$ & $A$ & $B$\\\midrule
1 & 14 & $(8,12)$ & \texttt{1-00101110-00-} & \texttt{1-11-10111--01}\\
\addlinespace[2pt]
2 & 15 & $(8,12)$ & \texttt{10--01011010001} & \texttt{1--11-1-1000---}\\
3 & 15 & $(8,12)$ & \texttt{1--01-0001000--} & \texttt{10--1-1----0-01}\\
4 & 15 & $(8,12)$ & \texttt{1-11-0000-00101} & \texttt{1-10--110----0-}\\
5 & 15 & $(8,12)$ & \texttt{1-10000010--011} & \texttt{10-11-111101-0-}\\
\addlinespace[2pt]
6 & 16 & $(8,12)$ & \texttt{1-0-00010-00-0--} & \texttt{1--10-001-0-1111}\\
7 & 16 & $(8,12)$ & \texttt{10--000-0-01-00-} & \texttt{1--100-1-0-01111}\\
8 & 16 & $(8,12)$ & \texttt{1001--001-001001} & \texttt{1-10--1010---0--}\\
\addlinespace[2pt]
9 & 17 & $(8,12)$ & \texttt{10---0100001-000-} & \texttt{1--1-0100-1010111}\\
10 & 17 & $(8,12)$ & \texttt{1-0-00-0--0000-01} & \texttt{1--0-111-10--000-}\\
11 & 17 & $(8,12)$ & \texttt{1-00010-011001001} & \texttt{1-1-00111100--10-}\\
12 & 17 & $(6,14)$ & \texttt{101000-000-0-000-} & \texttt{1-11-110001---111}\\
\addlinespace[2pt]
13 & 18 & $(8,12)$ & \texttt{1-00--0000-010100-} & \texttt{1-1----0000-01--01}\\
\addlinespace[2pt]
14 & 19 & $(8,12)$ & \texttt{1-0-0010000--00-00-} & \texttt{1--011-0-00-1001101}\\
15 & 19 & $(8,12)$ & \texttt{1-101000000000--011} & \texttt{1-1001--0--00-010--}\\
16 & 19 & $(6,14)$ & \texttt{10-00000-0101000001} & \texttt{1-01-101-01101110--}\\
17 & 19 & $(8,12)$ & \texttt{100-00101100010-00-} & \texttt{10--10100-10-101101}\\
\addlinespace[2pt]
18 & 20 & $(6,14)$ & \texttt{10-00011000100000001} & \texttt{1--11-1-10000100----}\\
19$^{\ast}$ & 20 & $(8,12)$ & \texttt{1-0101000000-010100-} & \texttt{1--110-0-00011010101}\\
20$^{\ast}$ & 20 & $(8,12)$ & \texttt{100001-110-0-0000001} & \texttt{1-100000-0--0--110--}\\
21$^{\ast}$ & 20 & $(8,12)$ & \texttt{1-0-00001000-000--0-} & \texttt{1-00--10-0111-000101}\\
22$^{\ast}$ & 20 & $(8,12)$ & \texttt{1-0000-00-0100--000-} & \texttt{1-010-0---0-1010-001}\\
\addlinespace[2pt]
23 & 21 & $(8,12)$ & \texttt{1001--00-001000100001} & \texttt{1-1-00010--01000--0--}\\
24 & 21 & $(8,12)$ & \texttt{10000-1-00---0000000-} & \texttt{1-1000010010-01---011}\\
25 & 21 & $(8,12)$ & \texttt{1010-00000-00010-0-0-} & \texttt{101-0-010-010-0101101}\\
\addlinespace[2pt]
26$^{\ast}$ & 24 & $(8,12)$ & \texttt{1-00000010--000000001101} & \texttt{1-1-00010--00--00010-00-}\\
27$^{\ast}$ & 24 & $(8,12)$ & \texttt{1-000---00000000100000-1} & \texttt{1-0-00010---00-00010-01-}\\
\addlinespace[2pt]
28$^{\ast}$ & 26 & $(8,12)$ & \texttt{1-00000000--000000001--001} & \texttt{1-0-010-10001000---0-0000-}\\
29$^{\ast}$ & 26 & $(8,12)$ & \texttt{1-000010--00000000--000001} & \texttt{1-001-0000---0-01-0001000-}\\
\addlinespace[2pt]
30$^{\ast}$ & 30 & $(8,12)$ & \texttt{1010000000-00100-0000100100001} & \texttt{101000001--0-010001--000-0000-}\\
\bottomrule
\end{tabular}
\caption{The primitive TCPs of weight $20$ with weight distributions $(6,14)$ and $(8,12)$. An asterisk marks a pair which does not appear in the tables of \cite{CGGK2006,CGK2007} (Section~\ref{sec:compare20}).}\label{tab:classes20}
\end{table}

\begin{table}[tbp]
\centering\small
\renewcommand{\arraystretch}{0.92}
\setlength{\tabcolsep}{5pt}
\begin{tabular}{@{}rrll@{}}\toprule
No. & $n$ & $A$ & $B$\\\midrule
31 & 14 & \texttt{1-1--00-0--011} & \texttt{10---1--100-0-}\\
\addlinespace[2pt]
32 & 15 & \texttt{1--01--01010-0-} & \texttt{1-1-00-00----01}\\
33 & 15 & \texttt{1-100-1001--011} & \texttt{100-1101111-00-}\\
34 & 15 & \texttt{1-10011----000-} & \texttt{1-0111-01-00101}\\
\addlinespace[2pt]
35 & 16 & \texttt{1--100100--00---} & \texttt{10-010101-1--001}\\
36 & 16 & \texttt{1-10---1000-00--} & \texttt{10-00-01-0-11101}\\
37 & 16 & \texttt{1-10-100-0---001} & \texttt{1-00--110--00-0-}\\
38 & 16 & \texttt{1-0-0-01100--10-} & \texttt{1-001--0-0--0-01}\\
39 & 16 & \texttt{10---00101-11001} & \texttt{10--0-1--100-00-}\\
40 & 16 & \texttt{10--1----001000-} & \texttt{10-0--10-0-1-001}\\
\addlinespace[2pt]
41 & 17 & \texttt{1--1001-0-0-000--} & \texttt{10-0-0-1001110-01}\\
42 & 17 & \texttt{1--10000110-0-101} & \texttt{1-00-11101100100-}\\
43 & 17 & \texttt{1--011-00-0001101} & \texttt{1-1-0--00--00010-}\\
44 & 17 & \texttt{1-1-00010-0--00--} & \texttt{100-1110-00--1001}\\
45 & 17 & \texttt{1-0-110001111000-} & \texttt{1-0-011-11-000001}\\
\addlinespace[2pt]
46 & 18 & \texttt{1--0101000-0-0--0-} & \texttt{1-0-01100-10-01001}\\
47 & 18 & \texttt{1-1--0-00000-010--} & \texttt{10--01-00--0-00101}\\
48 & 18 & \texttt{1-1-00000011--00--} & \texttt{100--0011-10011001}\\
49 & 18 & \texttt{1-0101--0-001-000-} & \texttt{1-0010--0011011001}\\
50 & 18 & \texttt{10--0-0-11-001000-} & \texttt{10-0--10-0-0-0-001}\\
\addlinespace[2pt]
51 & 19 & \texttt{1--0010--1-0010000-} & \texttt{1-000001-00-0----01}\\
52 & 19 & \texttt{1-1010010010-0100--} & \texttt{100101--00-11100001}\\
53 & 19 & \texttt{1-0-1001000--0-00--} & \texttt{10-01-1110-0000-001}\\
54 & 19 & \texttt{1-0-100000-01-01011} & \texttt{10-0011-0010111000-}\\
55 & 19 & \texttt{1-01-0-100011000011} & \texttt{10-0-01101-000--00-}\\
56 & 19 & \texttt{100-1-01100--100001} & \texttt{100-0101011011-000-}\\
\addlinespace[2pt]
57$^{\ast}$ & 20 & \texttt{1-10--0--0000-00-001} & \texttt{1-000--01000-1100-0-}\\
58$^{\ast}$ & 20 & \texttt{1-01-00001100---000-} & \texttt{1-001-0010-001101001}\\
59$^{\ast}$ & 20 & \texttt{1-00-0--0110000-001-} & \texttt{1-000--00-0--01000-1}\\
60 & 20 & \texttt{10--0-000-0001-1100-} & \texttt{10--00-000-1-00--001}\\
\addlinespace[2pt]
61 & 21 & \texttt{1-100001110-00-010001} & \texttt{1-01000011000011-0-0-}\\
62 & 21 & \texttt{1-00-000110-001010011} & \texttt{10-01-0-100001011000-}\\
\addlinespace[2pt]
63 & 22 & \texttt{1--1-10000000000--00--} & \texttt{10-000-10100---0000-01}\\
64 & 22 & \texttt{1-0-10--00011000001001} & \texttt{1-000-00-0--0011-0000-}\\
65 & 22 & \texttt{1-0-0-010-000--00-0001} & \texttt{1-0-00-0-010-00011000-}\\
66 & 22 & \texttt{1-0000-1--00-1000000--} & \texttt{10-0-0010---00-0010001}\\
67 & 22 & \texttt{101-0100-00100-0001101} & \texttt{101001--11001000000-0-}\\
68 & 22 & \texttt{10100-10-0001--0-0000-} & \texttt{10100001---10011000001}\\
\addlinespace[2pt]
69 & 23 & \texttt{1--010100000-0--0-0000-} & \texttt{1-0-1001100000-01000-01}\\
70 & 23 & \texttt{1--00-11000000010100101} & \texttt{1-0--0000-111-00000000-}\\
71 & 23 & \texttt{1-1000-00-00000--0010--} & \texttt{10001-100110-00--000001}\\
72 & 23 & \texttt{1-100010-00000-0--0010-} & \texttt{1-0000110-000-001101001}\\
73 & 23 & \texttt{1-00010-00-0---0000100-} & \texttt{1-000000-10-0010110-001}\\
74 & 23 & \texttt{10-000-01000--001100101} & \texttt{1000-00--1-0-1000-0000-}\\
75 & 23 & \texttt{100-0100-00-00011-10001} & \texttt{100-0000-10010---0-000-}\\
\addlinespace[2pt]
76$^{\ast}$ & 25 & \texttt{1-10-0010000000111010000-} & \texttt{1-00000-0100-010000-01101}\\
77$^{\ast}$ & 25 & \texttt{1-010000-001010011000100-} & \texttt{1-0010-0-00010-0--0000001}\\
78$^{\ast}$ & 25 & \texttt{1-00110000100001-00--0001} & \texttt{1-00101000-0100110001000-}\\
79$^{\ast}$ & 25 & \texttt{10--00000-10-1010000-000-} & \texttt{10-00-0-000000---0001-001}\\
\addlinespace[2pt]
80$^{\ast}$ & 28 & \texttt{1-0-000-0100000-010000001101} & \texttt{1-00--00000-1100-00000000-0-}\\
\addlinespace[2pt]
81$^{\ast}$ & 33 & \texttt{100-0-000010-0000000-010000101001} & \texttt{1000-000-0-0-010000000-00010-000-}\\
\bottomrule
\end{tabular}
\caption{The primitive TCPs of weight $20$ with weight distribution $(10,10)$. An asterisk marks a pair which does not appear in the tables of \cite{CGGK2006,CGK2007} (Section~\ref{sec:compare20}).}\label{tab:balanced20}
\end{table}
\clearpage
\subsection*{Supplementary material and data availability}
The supplementary material provides further details of the computations and their verification. The programs, computational records and representatives of all $123$ inequivalent primitive pairs are available on Zenodo~\cite{Archive}.

\subsection*{Funding}
This research did not receive any specific grant from funding agencies in the public, commercial, or not-for-profit sectors.

\subsection*{Declaration of competing interest}
The authors declare no competing interests.

\subsection*{Declaration of generative AI and AI-assisted technologies in the manuscript preparation process}
During the preparation of this work the authors used ChatGPT (OpenAI) to assist with the literature search and with language improvements. After using this tool, the authors reviewed and edited the content as needed and take full responsibility for the content of the published article.

\end{document}